%% file: main.tex
\documentclass{article}

\input{packages}

\usepackage[
backend=biber,
style=alphabetic,
maxalphanames=5, minalphanames=5,
sorting=nty
]{biblatex}
\DeclareLabelalphaTemplate{
  \labelelement{
    \field[final]{shorthand}
    \field{label}
    \field[strwidth=1,strside=left]{labelname}           %
  }
}
\AtEveryBibitem{
  \clearfield{issn}
  \clearfield{doi}
  \clearfield{url}
}

\DeclareFieldFormat[article,book,thesis,misc]{title}{\mkbibemph{#1}}
\DeclareFieldFormat{journaltitle}{#1}
\renewbibmacro*{in:}{}

\DeclareFieldFormat[article,book]{volume}{\textbf{#1}}
\DeclareFieldFormat[article]{number}{no.~#1}
\DeclareFieldFormat{pages}{#1}
\DefineBibliographyStrings{english}{phdthesis = {Ph.D. thesis}}

\renewbibmacro*{journal+issuetitle}{%
  \usebibmacro{journal}%
  \setunit*{\addspace}%
  \printfield{volume}%
  \setunit*{\addspace}%
  \printtext[parens]{\printdate}%
  \setunit*{\addcomma\space}%
  \printfield{number}%
  \newunit}

\NewDocumentCommand{\ssum}{
	e{_}
}{
	\IfValueTF{#1} {
		\sum_{\substack{#1}}	
	}{
		\sum
	}
}

\usepackage{cancel}
\usepackage{todonotes}

\usepackage{thmtools}

\usepackage{cleveref}

\newenvironment{proof}{{\emph{Proof.} }}{\hfill \( \square \) 
}
\newtheorem{theorem}{Theorem}
\newtheorem{proposition}[theorem]{Proposition}
\newtheorem{corollary}[theorem]{Corollary}
\newtheorem{lemma}[theorem]{Lemma}
\newtheorem{conjecture}{Conjecture}

\usepackage{array}
\newcolumntype{C}{>{\displaystyle}c}

\title{The ratios conjecture for the Riemann zeta function}
\author{Thurman Ye}
\begin{document}

\maketitle

\input{intro}

\input{preliminaries.tex}

\input{R.tex}

\input{rational_twist_second_moment.tex}

\input{applications2.tex}

\printbibliography
\noindent\rule{4cm}{0.4pt} %

\medskip
\noindent\textsc{Thurman Ye}, Mathematics Department, UC Irvine,\\
Rowland Hall, Irvine 92617, California USA \\
\textit{E-mail address:} \texttt{thurmay@uci.edu}

\end{document}

%% file: packages.tex
\usepackage{graphicx} %

\usepackage{mathtools}
\usepackage{amssymb}
\usepackage[unicode, psdextra]{hyperref}

\hypersetup{
    unicode=true, %
    colorlinks=true, %
    linkcolor=cyan,
}

\hypersetup{bookmarksnumbered}

\usepackage{multirow}
\usepackage{esint}

%% file: intro.tex
\begin{abstract} 
	Assuming the Riemann hypothesis, we verify the leading asymptotic of the
	ratios conjecture for the moment of two over two factors of the Riemann
	zeta function, provided that the shifts in denominator are real and
	sufficiently large. This follows the work of Bui, Florea, and Keating on
	the analogous problem over function fields, as well as that of Bui, Florea,
	and Heycock on the negative moments of zeta.
\end{abstract}

\section{Introduction}

\subsection{Background and main results}

The value distribution of the Riemann zeta function on the critical line is of
principal interest in number theory.  For \( k > 0 \) the \( (2k)
\)\textsuperscript{th} moment is defined by \[ I_k(T) = \int_0^T |\zeta (
\tfrac{1}{2} + \mathsf{i}t)|^{2k} \,\mathrm{d}t \] and of interest is the
behavior as \( T \to \infty \). To date, asymptotic formulae have been computed
only for \( k=1 \) \cite{1918HardyLittlewood}  and \( k=2 \) \cite{1928Ingham}.
It is conjectured that \[ I_k(T) \sim g_k a_k T \log^{k^2} T \] for an
arithmetic constant \( a_k \), defined by a certain Euler product and constant \(
g_k \) arising from an analogous moment in random matrix theory. Keating and
Snaith computed \( g_k \) \cite{2000KeatingSnaith} and posited its connection
to \( I_k(T) \). For integer \( k \), the conjecture was refined by Conrey,
Farmer, Keating, Rubinstein, and Snaith \cite{2005CFKRS} to include lower
powers of \( \log T \).

It is natural to extend the discussion to \textit{negative} moments of zeta,
and furthermore to ratios of zeta. In this paper we focus on the \( 2/2 \)
ratio, that is \begin{equation} \label{definition of 2/2 moment} R \coloneqq
	\int_\mathbb{R} \frac{\zeta(\tfrac{1}{2} + \mathsf{i}t+\alpha)
\zeta(\tfrac{1}{2} - \mathsf{i}t+\beta)}{\zeta(\tfrac{1}{2} +
\mathsf{i}t+\gamma)\zeta(\tfrac{1}{2} - \mathsf{i}t+\delta)} \phi
\biggl(\frac{t}{T}\biggr) \,\mathrm{d}t \end{equation}
for \( \phi \) a test function on \( \mathbb{R} \) and small shifts \(
\alpha,\beta,\gamma,\delta \) possibly depending on \( T \). This 
is well-posed if the Riemann hypothesis (RH) is assumed.\footnote{
	A Lean-verified proof of the Riemann hypothesis has recently been announced \cite{2026Alpoge}; in this paper we still state which claims rely on
the truth of the Riemann hypothesis.} Farmer \cite[eq.\
(7.4)]{1993Farmer} gave an early conjecture for the
leading asymptotic of \( R \) without any smoothing,
namely
\begin{equation} \label{Farmer ratios conjecture} R \sim T \biggl[1 +
		(1-T^{-\alpha-\beta}) \frac{(\alpha - \gamma)(\beta - \delta)}{(\alpha
+ \beta) (\gamma + \delta)}\biggr] \end{equation} on the assumption \(
\alpha,\beta,\gamma,\delta \ll (\log T)^{-1} \). Later, Conrey, Farmer, and
Zirnbauer \cite{2008ConreyFarmerZirnbauer} extended the work in
\cite{2005CFKRS} to obtain conjectures for ratios of \( L \)-functions,
including for \( R \): \begin{conjecture}[{\cite{2008ConreyFarmerZirnbauer}},
	Conjecture 5.1] \label{conj:ratios conjecture} Assume RH. For nice test functions \(
	\phi \) and nice shifts \( \alpha \), \( \beta \), \( \gamma \), \( \delta
	\), the \( 2/2 \) moment \eqref{definition of 2/2 moment} satisfies
	\begin{equation} \label{eq:2/2 ratios conjecture formula} \begin{aligned} R &=
		\int_\mathbb{R} \frac{\zeta(\tfrac{1}{2} + \mathsf{i}t+\alpha)
			\zeta(\tfrac{1}{2} - \mathsf{i}t+\beta)}{\zeta(\tfrac{1}{2} +
			\mathsf{i}t+\gamma)\zeta(\tfrac{1}{2} - \mathsf{i}t+\delta)} \phi
			\biggl(\frac{t}{T}\biggr) \,\mathrm{d}t \\ &= \int_\mathbb{R}
			\biggl[ ZA(\alpha, \beta, \gamma, \delta) + \biggl( \frac{t}{2\pi}
				\biggr)^{-\alpha-\beta} ZA(-\beta, -\alpha, \gamma, \delta)
	\biggr]\phi \biggl(\frac{t}{T}\biggr) \,\mathrm{d}t \\ &\quad +
\mathsf{O}(T^{\frac{1}{2} + \varepsilon}).  \end{aligned} \end{equation}
	\end{conjecture} The product \( ZA(\alpha,\beta,\gamma, \delta) = Z(\alpha,
	\beta, \gamma, \delta) \times A(\alpha,\beta,\gamma,\delta) \) is defined
	by \begin{equation} \label{eq:zeta ratio Z in ratios conjecture}
		Z(\alpha,\beta,\gamma,\delta) =
		\frac{\zeta(1+\alpha+\beta)\zeta(1+\gamma+\delta)}{\zeta(1+\alpha+\delta)
		\zeta(1+\beta+\gamma)} \end{equation} and the Euler product
\begin{equation} \label{eq:Euler product A in ratios conjecture}
	\begin{aligned} A(\alpha,\beta,\gamma,\delta) &= \prod_p
		\frac{(1-1/p^{1+\gamma+\delta})(1-1/p^{1+\beta+\gamma} -
			1/p^{1+\alpha+\delta} +
			1/p^{1+\gamma+\delta})}{(1-1/p^{1+\beta+\gamma})
			(1-1/p^{1+\alpha+\delta})} \\ &= 
			\prod_p \biggl(1 - \frac{(1/p^{1+\alpha+\gamma}-1/p^{1+2\gamma})(1/p^{1+\beta+\delta}-1/p^{1+2\delta})}{(1-1/p^{1+\alpha+\delta})(1-1/p^{1+\beta+\gamma})}\biggr).
	\end{aligned} 
\end{equation} 
Since \( A(0,0,0,0)=1 \), we recover Farmer's conjecture \eqref{Farmer ratios
conjecture} from \Cref{conj:ratios conjecture} by taking \( \phi \) to be a sharp cutoff function. For general \( \phi \) defined on \( (0,\infty) \), we write \( \widetilde{\phi}(s) = \int_0^\infty \phi(x) x^{s-1} \,\mathrm{d}x \) for the Mellin transform of \( \phi \); then the integral on the right-hand side of \eqref{eq:2/2 ratios conjecture formula} is equal to \( T \) times
\begin{multline} \label{eq:definition of main term leading order calM}
	\mathcal{M}(\alpha,\beta,\gamma,\delta) \coloneqq \widetilde{\phi}(1) ZA(\alpha,\beta,\gamma,\delta) \\
	+ \biggl(\frac{T}{2\pi}\biggr)^{-\alpha-\beta} \widetilde{\phi}(1-\alpha-\beta) ZA(-\beta,-\alpha,\gamma,\delta).
\end{multline}

In the statement of the Conjecture we do not precisely state what it means for
\( \phi \) or the shifts to be ``nice.'' In this paper we always
take \( \phi \) to be a compactly supported smooth function on \( (0,\infty)
\) so that the Mellin transform \( \widetilde{\phi} \) is well-behaved. The possible ranges of shifts are further dissected in \Cref{sec:shift range}. A major
difficulty comes from the size of the shifts \( \gamma \), \( \delta \) in
denominator: the smaller they are, the more one deals with poles
on the critical line. %

Progress on the ratios conjecture is recent.  For quadratic \( L \)-functions
over function fields, Bui, Florea, and Keating \cite{2023BuiFloreaKeating}
obtained upper bounds for negative moments for sufficiently large \(
\mathsf{o}(1) \) shifts in denominator, and showed how they
could be used to obtain the ratios conjecture up to the \( 3/3 \) moment.  On
the other hand, using geometric methods, Wang \cite{2024Wang} obtained a
uniform power-saving error term for arbitrarily many quadratic \( L
\)-functions, but shifts of arbitrarily small fixed size.

Even more recently, Bui and Florea \cite{2024BuiFlorea}
obtained the first nontrivial bounds for negative
moments of the zeta function. The bounds were sharpened
with Heycock \cite{2026BuiFloreaHeycock} via
large-deviation estimates for \( \log |\zeta| \). We
incorporate these bounds with the approach of
\cite{2023BuiFloreaKeating} to obtain our main result.

\begin{theorem} \label{2/2
	ratio theorem} Assume RH.  Fix a compactly
	supported smooth function \( \\ \phi : (0,\infty) \to
	\mathbb{C} \) and \( \varepsilon > 0 \). There exists a constant \( C = C(\varepsilon) > 0 \) such that uniformly for complex-valued shifts \( \alpha,\beta =
	\mathsf{o}(1) \) and positive shifts \( \gamma,\delta \) satisfying 
	\begin{equation} \label{eq:ratio theorem denominator shift condition}
			\frac{C}{(\log T)^{\frac{1}{2}-\varepsilon}} \le
			\gamma,\delta = \mathsf{o}(1),
		\end{equation} the asymptotic \( R = T \cdot \mathcal{M}(\alpha,\beta,\gamma,\delta) + \mathcal{E}_0 \) of \Cref{conj:ratios conjecture} holds with error term
			\begin{equation} \label{eq:2/2 ratio theorem error term E0}
				\mathcal{E}_0 = \mathsf{O}(T^{1-(\frac{1}{2}-\varepsilon) \min(\gamma,\delta)} \times
			T^{-\min(0,\Re \alpha)-\min(0,\Re \beta)}).
			\end{equation}

\end{theorem}
We make some initial observations about the error term:
\begin{itemize}
	\item An asymptotic formula is achieved away from the zeros of \( \mathcal{M} \) when \( \\ -\min(0,\Re \alpha)-\min(0,\Re \beta) \) is smaller than \( (\frac{1}{2}-\varepsilon) \min(\gamma,\delta) \). 
	\item We could omit the factor of \( T^{-\min(0,\Re \alpha)-\min(0,\Re \beta)} \) by stipulating \( \Re \alpha , \Re \beta > -C_0/\log T \) for some \( C_0 >0 \) in the statement of the Theorem.
	\item In light of the bound \eqref{eq:bound for calM}, the author expects that \( T^{-\min(0,\Re \alpha)-\min(0,\Re \beta)} \) can be replaced with \( \max(1, T^{-\Re(\alpha+\beta)}) \), but the Hölder estimates employed in this paper are perhaps insufficient.
	\item The \( \frac{1}{2} \) in \( \mathcal{E}_0 \) is an artifact of using Dirichlet polynomials of length \( \approx T^{\frac{1}{2}} \) to approximate the reciprocal of zeta near the critical line.
\end{itemize}

In the process of computing \( R \) we require an extension of Bettin and
Fazzari's asymptotic for the twisted second moment of zeta \cite[Proposition
1.5]{2024BettinFazzari}. We isolate this result as follows.

\begin{proposition} \label{prop:second moment rational twist}
	For integers \( h,k \ge 1 \) and a compactly supported smooth function \( \phi : (0,\infty) \to \mathbb{C} \), consider the twisted second moment
\begin{equation}
	I_{\alpha,\beta}(h,k) \coloneqq \int_\mathbb{R} \biggl(\frac{h}{k}\biggr)^{\mathsf{i} t} \zeta(\tfrac{1}{2} + \mathsf{i} t + \alpha) \zeta(\tfrac{1}{2} - \mathsf{i} t + \beta) \phi\biggl(\frac{t}{T}\biggr) \,\mathrm{d}t. \label{second moment rational twist definition}
\end{equation}
Fix \( \varepsilon > 0 \). If \( (h,k) = 1 \) and \( hk \le T^{1-\varepsilon} \), then we have uniformly for complex-valued shifts \( \alpha,\beta = \mathsf{o}(1) \) that %
	\begin{equation} \label{eq:second moment rational twist formula}
		I_{\alpha,\beta}(h,k) = \frac{T}{h^{\frac{1}{2}+\alpha} k^{\frac{1}{2}+\beta}} F \biggl(\frac{T}{2\pi hk}; \alpha+\beta\biggr) + \mathsf{O}(T^{\frac{1}{2}+\varepsilon}), %
	\end{equation}
	where
	\begin{equation} \label{eq:definition of kernel F}
		F(x;s) \coloneqq \frac{1}{2\pi \mathsf{i}} \int_{(1)} \biggl(\frac{1}{w}+\frac{1}{w+s}\biggr)\widetilde{\phi}(1+w) x^w \zeta(1+2w+s) \,\mathrm{d}w.
	\end{equation}
\end{proposition}

The function \eqref{eq:definition of kernel F} satisfies the same asymptotics as the kernel in \cite{2024BettinFazzari}. Namely, for any \( C > 0 \), we have uniformly in \( s = \mathsf{o}(1) \) that
\[ %
	F(x;s) 
	= 
	\begin{cases}
		\widetilde{\phi}(1) \zeta(1+s) + x^{-s} \widetilde{\phi}(1-s) \zeta(1-s) + \mathsf{O}_C(x^{-C})& \text{as } x \to \infty, \\
		\mathsf{O}_C(x^{C}) & \text{as } x \to 0^+.
	\end{cases}
\]
These asymptotics will not be used directly in this paper, but they are echoed through the work in \Cref{sec:main term evaluation}.

For \( s=\mathsf{o}(1) \) and \( x \gg 1 \) we have the essentially tight bound \( F(x;s) \ll x^\varepsilon \), so the stated range \( hk \le T^{1-\varepsilon} \) is about as far as we can go. Nevertheless we evidently expect an asymptotic formula whenever \( h/k \) or \( k/h \) is sufficiently close to an integer, even for large \( hk \).

For arbitrary \( h \) and \( k \) we trivially have \( I_{\alpha,\beta}(h,k) \ll T^{1+\varepsilon} \) (by Cauchy-Schwarz on Ingham's \cite{1928Ingham} shifted second moment, say). Summing the asymptotic over \( h \) and \( k \), we thus obtain the second moment of zeta twisted by two Dirichlet polynomials:

\begin{corollary} \label{cor:second moment double twist}
	Let \( \phi \), \( \alpha \), \( \beta \), \( \varepsilon \) be as in \Cref{prop:second moment rational twist}.
	For Dirichlet series \( A(s) = \sum_{n \ge 1} a_n n^{-s} \), \( B(s) = \sum_{n \ge 1} b_n n^{-s} \) with \( A(\frac{1}{2}+\mathsf{i}t) \), \( B(\frac{1}{2}-\mathsf{i}t) \) absolutely convergent, we have %
\begin{multline*} 
	\int_\mathbb{R} A(\tfrac{1}{2} + \mathsf{i}t) B(\tfrac{1}{2}-\mathsf{i}t)\zeta(\tfrac{1}{2}+\mathsf{i}t+\alpha) \zeta(\tfrac{1}{2}-\mathsf{i}t+\beta) \phi \biggl(\frac{t}{T}\biggr) \,\mathrm{d}t \\
	= T \sum_{h,k = 1}^\infty \frac{a_k b_h (h,k)^{1+\alpha+\beta}}{h^{1+\alpha} k^{1+\beta}} F \biggl(\frac{T(h,k)^2}{2 \pi hk}; \alpha+\beta\biggr) + \mathcal{E}
\end{multline*}
with \( F(x;s) \) as in \eqref{eq:definition of kernel F} and error term
\[
	\mathcal{E} = \mathsf{O} \biggl( T^{\frac{1}{2} + \varepsilon} \sum_{hk \le T^{1-\varepsilon}} \frac{|a_h b_k|}{(hk)^{\frac{1}{2}}}\biggr) + \mathsf{O}\biggl(T^{1+\varepsilon} \sum_{hk > T^{1-\varepsilon}} \frac{|a_h b_k|}{(hk)^{\frac{1}{2}}} \biggr).
\]
The main term sum can be truncated to \( hk \le T^{1-\varepsilon} \) with the same error term.
\end{corollary}
Note that the main term has \( a_k b_h \), not \( a_h b_k \). This gives an asymptotic formula if \( a_n, b_n \) are supported up to \( n \ll T^{\frac{1}{2}-\varepsilon} \) and satisfy \( a_n, b_n \ll_\varepsilon n^\varepsilon \) for all \( \varepsilon > 0 \). It also works for smoothly truncated Dirichlet series of the same rough length; this observation is used in \Cref{sec:R computation}.

\subsection{The ranges of shifts} \label{sec:shift range}
We now discuss the ranges of shifts chosen for \Cref{2/2 ratio theorem}. Conrey and Snaith \cite{2007ConreySnaith} suggested that \Cref{conj:ratios conjecture} should hold whenever \eqref{eq:Euler product A in ratios conjecture} converges, and as long as the following bounds hold:
\begin{gather}
	\Re \gamma, \Re \delta > \frac{1}{\log T}, \label{ratio conjecture denominator shift condition} \\
	\Im \alpha,\Im \beta,\Im \gamma,\Im \delta \ll T^{1-\varepsilon}. \label{ratio conjecture imaginary condition}
\end{gather}
A sufficient condition for the convergence of \eqref{eq:Euler product A in ratios conjecture} is all the shifts having real part greater than \( -1/4 \). 

On the other hand, we do not restrict all the way to \( \alpha,\beta = \mathsf{O}(1/\log T) \) as is common in results on shifted moments (for example \cite{2011Chandee}, \cite{2010HughesYoung}, \cite{2024BettinFazzari}). The relaxed assumption \( \alpha,\beta = \mathsf{o}(1) \) allows us to derive results like \Cref{cor:logarithmic derivative moment} below; the cost is the factor of \( T^{-\min(0,\Re \alpha)-\min(0,\Re \beta)} \) in \eqref{eq:2/2 ratio theorem error term E0}.

The lower bound \eqref{ratio conjecture denominator shift condition} naturally arises as the order of the spacing between zeta zeros. The discrepancy with \eqref{eq:ratio theorem denominator shift condition} reflects the reliance of this work on nearly tight upper bounds for negative moments of zeta. For instance, Bui and Florea \cite{2024BuiFlorea} refined Gonek's original conjecture \cite{1989GonekNegativeMoments} on the negative second moment for shifts \( 0 < \Delta < \frac{1}{2} \) to the form
\begin{equation} \label{eq:fourth negative moment asymptotic form}
	\int_T^{2T} \frac{1}{|\zeta(\frac{1}{2}+\mathsf{i}t+\Delta)|^{2}} \,\mathrm{d}t \asymp \frac{T}{\Delta},
\end{equation}
and prove the upper bound here, up to a logarithmic factor, in the range
\begin{equation} \label{eq:ratio theorem first denominator shift condition}
	\Delta \gg \frac{(\log \log T)^{4+\varepsilon}}{(\log T)^{\frac{1}{2}}}.
\end{equation}
That logarithmic factor was removed by Bui, Florea, and Heycock in \cite{2026BuiFloreaHeycock} for the slightly smaller \( \Delta \) given in \Cref{lem:negative zeta moment bound}. Following Sections \ref{sec:bound for IDelta} and \ref{sec:bound for E0}, we see that any improvement in the range of \( \Delta \) for the \( (2+\varepsilon) \)\textsuperscript{th} negative moments would immediately improve \Cref{2/2 ratio theorem}.

Lastly, the author expects there is not too much difficulty in extending the results to imaginary shifts of the size in \eqref{ratio conjecture imaginary condition}. The essential ingredients are there: the negative moment bounds of \cite{2024BuiFlorea}, \cite{2026BuiFloreaHeycock} are the same for complex-valued shifts with imaginary parts of size \( \mathsf{O}(T^{1-\varepsilon}) \) up to bigger constants. As for extending \Cref{prop:second moment rational twist}, Bettin \cite{2010Bettin} has established the asymptotic formula for the second moment for shifts with imaginary parts up to \( \mathsf{O}(T^{2-\varepsilon}) \) and real parts of size \( \ll 1/\log T \), and this was extended by Dutta, Ghoshal, and Rajkumar \cite{2024DuttaGhoshalRajkumar} to \( \mathsf{O}(1) \) real parts. (Ingham \cite{1928Ingham} had already obtained the result for shifts with bounded real \textit{and} bounded imaginary parts.) Essential to these arguments are Stirling-type estimates against the gamma factors in the functional equation for zeta. For simplicity we stick with \( \mathsf{o}(1) \) imaginary parts in most of this paper, but we have taken the time to note the dependence of the Stirling estimates on the imaginary parts of the shifts (see the end of \Cref{sec:prior}).

\subsection{Applications} 

As detailed by Conrey and Snaith \cite{2007ConreySnaith}, \Cref{conj:ratios conjecture} has some nice applications; in this section we recall a few. For instance, the ratios conjecture is applied to compute the second mollified moment against a mollifier of length \( T^\theta \) for arbitrarily large \( \theta \) (Theorem 5.1 of their paper). Actually, Farmer \cite{1993Farmer} proved that ``\( \theta = \infty \)'' implies \eqref{Farmer ratios conjecture}, so the mollified moment problem is essentially equivalent to \Cref{conj:ratios conjecture}. 

The equation \eqref{eq:main term as double Dirichlet series M} expresses the main term of \Cref{2/2 ratio theorem} as the second mollified moment and \Cref{sec:main term evaluation} gives an asymptotic formula for it up to \( \theta < \frac{1}{2} \). But such an asymptotic was already computed unconditionally in the early work of Balasubramanian, Conrey, and Heath-Brown \cite{1985BalasubramanianConreyHeathBrown} up to \( \theta < \frac{1}{2} + \frac{1}{34} \).  %

From the ratios conjecture, moments of the logarithmic derivative of zeta are derived. They have also been derived under RH and explicit assumptions on the vertical spread of zeros; see e.g.\ \cite{2001GoldstonGonekMontgomery}, \cite{2023Ge}. By uniformity of the error terms in the shifts, \eqref{eq:2/2 ratios conjecture formula} can be differentiated with respect to \( \alpha \) and \( \beta \); then setting \( \alpha=\gamma \), \( \beta=\delta \) yields a conjectural formula for the second moment of \( \zeta'/\zeta \). As noted in \cite{2001GoldstonGonekMontgomery}, the early work of Selberg \cite{1943Selberg}, \cite{1944Selberg} produces the leading order asymptotic
\[ 
	\int_1^T \biggl|\frac{\zeta'}{\zeta}(\tfrac{1}{2}+\mathsf{i}t+\gamma)\biggr|	 ^2 \,\mathrm{d}t \sim T \sum_{n=2}^\infty \frac{\Lambda^2(n)}{n^{1+2\gamma}} \quad \text{uniformly for \( \gamma \log T \to \infty \).}
\]
With \Cref{2/2 ratio theorem} we recover this asymptotic in only a narrower range of shifts, but we do procure an explicit error term.

\begin{corollary} \label{cor:logarithmic derivative moment}
	Assume RH. Let \( \phi : (0,\infty) \to \mathbb{C} \) be a compactly supported smooth function and fix \( \varepsilon > 0 \). Uniformly for positive shifts \( \gamma,\delta \) satisfying \eqref{eq:ratio theorem denominator shift condition}, we have
\begin{equation} 
	\int_\mathbb{R} \frac{\zeta'}{\zeta} (\tfrac{1}{2} + \mathsf{i}t + \gamma) \frac{\zeta'}{\zeta}(\tfrac{1}{2} - \mathsf{i}t + \delta) \phi \biggl(\frac{t}{T}\biggr) \,\mathrm{d}t = T \widetilde{\phi}(1) \sum_{n=2}^\infty \frac{\Lambda^2(n)}{n^{1+\gamma+\delta}} + \mathcal{E}_0'
\end{equation}
where
\[
	\mathcal{E}_0' = \mathsf{O}(T^{1-(\frac{1}{2}-\varepsilon) \min(\gamma,\delta)}).
\]

\end{corollary}

With shifts in the full range \eqref{ratio conjecture denominator shift condition}, \eqref{ratio conjecture imaginary condition}, the second moment of the logarithmic derivative yields a general form of Montgomery's pair correlation conjecture \cite[Section 4]{2007ConreySnaith}. The relationship between the pair correlation conjecture and primes in short intervals has been explored in many works, for instance in \cite{2001GoldstonGonekMontgomery}, \cite{2016ConreyKeating}. Very recently, Lee \cite{2026Lee} used \Cref{conj:ratios conjecture} (with a relaxed error term) directly to obtain the twin prime conjecture in the form
\begin{equation}
	\label{eq:twin prime conjecture}
	\sum_{n \le x} \Lambda(n) \Lambda(n+h) = \mathfrak{S}(h) x + \mathsf{o}(x) \quad (h \text{ fixed, } x \to \infty).
\end{equation}
Here \( \mathfrak{S}(h) \) is an explicit constant. Gou, Wang, and Xu \cite{2026GouWangXu} refined \eqref{eq:twin prime conjecture} with power-savings depending on the error term assumed in \Cref{conj:ratios conjecture}.

\paragraph*{Organization of the paper.} The remainder of this paper is organized as follows. In \Cref{sec:preliminaries} we collect past results used in this work and fix the notation to be used throughout the rest of the paper. In \Cref{sec:R computation} we prove \Cref{2/2 ratio theorem}. In \Cref{sec:zeta moment double twist} we prove \Cref{prop:second moment rational twist}, and in \Cref{sec:application} we prove \Cref{cor:logarithmic derivative moment}.

%% file: preliminaries.tex
\section{Preliminaries} \label{sec:preliminaries}

\subsection{Parameters and notation} \label{sec:parameters and notation}

In this section we fix conventions for the rest of the paper. Consider the integral
\[
	\frac{1}{2\pi \mathsf{i}} \int_{\sigma-\mathsf{i} \infty}^{\sigma+\mathsf{i} \infty} f(z) \,\mathrm{d}z = \lim_{t \to \infty} \frac{1}{2\pi \mathsf{i}} \int_{\sigma - \mathsf{i} t}^{\sigma + \mathsf{i} t} f(z) \,\mathrm{d}z
\]
as the real number \( \sigma \) varies. When they have the same value for all \( \sigma \) in an interval \( \mathcal{I} \), we write
\begin{equation} \label{eq:vertical line integral notation}
	\fint_{(\mathcal{I})} f(z) \,\mathrm{d}z 
\end{equation}
to represent the common value. We use the same notation for a singular value, e.g. \( \fint_{(2)} = \frac{1}{2\pi\mathsf{i}} \int_{2 - \mathsf{i} \infty}^{2 + \mathsf{i} \infty} \).

The letters \( \varepsilon \) and \( C \) respectively represent small and large strictly positive numbers that may vary from line to line, and the implicit constants in estimates may depend on \( \varepsilon \) and \( C \).

Now for some functions. We fix an odd function \( G(z) \), holomorphic on \( \mathbb{C} \setminus \{0\} \) with a simple pole of residue \( 1 \) at \( z=0 \), satisfying bounds of the form
\[ 
	|G(x + \mathsf{i}y)| \ll_{x_0} \frac{g(y)}{(x^2+y^2)^{\frac{1}{2}}} \mathrlap{ \qquad \begin{gathered}
		\text{for all } x_0 > 0, \\ |x| \le x_0
	\end{gathered}}
\]
where \( g \ge 0 \) is a rapidly decreasing even function, say
\begin{equation} \label{g assumptions}
	g(y) \ll_C \min(1, |y|^{-C}) \mathrlap{\quad \text{for all } C > 0.}
\end{equation}
For example we may take \( G(z) = \exp(z^2)/z \). Implicit constants may depend on \( g \). 

Associated to \( G \) is the inverse Mellin integral
\begin{equation} \label{Winf Mellin integral}
	W_\infty(x) \coloneqq \fint_{(> 0)} G(z) x^{-z} \,\mathrm{d}z.
\end{equation}
For \( W_\infty \) we differentiate under the integral sign and shift to \( \Re z = \pm C \) to obtain
\begin{equation} \label{upper bound to derivatives of Winf}
	W_\infty^{(j)}(x) \ll_{C,j} \min(1, x^{-C})
\end{equation}
for all integers \( j \ge 0 \).

\subsection{Lemmata and prior results} \label{sec:prior}

In this section we develop some ingredients that will be used in the proofs of the main results. The first two regard negative powers of zeta.

\begin{lemma} \label{pointwise bound for zeta}
	Assume RH. Suppose \( \Delta > 0  \) satisfies \( \Delta \gg (\log T)^{-C} \) for some \( C > 0 \). For any constants \( 0<a < b<\infty \), we have uniformly in \( aT \le t \le bT \) and \( \Delta \) that
	\[ 
		\frac{1}{|\zeta(\frac{1}{2}+ \mathsf{i}t + \Delta)|} \ll t^{\mathsf{O}(1)}
	\]
	where the \( \mathsf{O} \)-term may depend on \( C \), \( a \), and \( b \).
\end{lemma}

\begin{proof}
	In the range \( \Delta \ll 1/\log \log T \), Bui and Florea \cite[Lemma 2.2]{2024BuiFlorea}  obtained the bound
\[ 
	\begin{aligned}
		\log \frac{1}{|\zeta(\frac{1}{2} + \mathsf{i}t + \Delta)|} 
			&\le \frac{\log t}{\log \log t} \biggl(\frac{1}{2} + \mathsf{O} \biggl(\frac{1}{\log \log t}\biggr)\biggr) \log \frac{1}{1 - (\log t)^{-2\Delta}} \\
			& \qquad \qquad + \mathsf{O} \biggl(\frac{\log t}{\log \log t}\biggr).
	\end{aligned}
\]
	(Their result is stated for \( \Delta = \mathsf{o}(1/\log \log T) \) but the proof is still valid for this range.) With the elementary inequality \( \frac{1}{1-\mathsf{e}^{-x}} \le 1 + \frac{1}{x} \), this becomes 
\[ 
	\log \frac{1}{|\zeta(\frac{1}{2} + \mathsf{i}t + \Delta)|} \ll \frac{\log t}{\log \log t}\times \log \biggl(1 + \frac{1}{2 \Delta \log \log t}\biggr).
\]
	Hence \( |\zeta(\frac{1}{2} + \mathsf{i}t + \Delta)|^{-1} \) is bounded polynomially in \( t \) if \( \Delta \gg (\log t)^{-C} \), and we have the result in the range \( (\log t)^{-C} \ll \Delta \ll (\log \log t)^{-1} \). The bound for larger values of \( \Delta \) follows from an application of the Phragmén-Lindelöf theorem, or the bounds obtained by Carneiro and Chandee \cite{2010CarneiroChandee} 
	for \( \Delta \gg (\log \log t)^{-1} \).
    
\end{proof}

Carneiro and Chandee obtained a first bound for \( \log 1/|\zeta(\frac{1}{2}+\Delta+\mathsf{i}t)| \) in the range \( \Delta = \mathsf{O}(1/\log \log t) \), but it is only sufficient to obtain the Lemma for \( \Delta \gg (\log \log t)^{-1} \), which is beyond our bound \eqref{eq:ratio theorem denominator shift condition}. Hence we have applied the improvement by Bui and Florea.

\begin{lemma} \label{lem:negative zeta moment bound}
	Assume RH. Fix \( k > \frac{1}{2} \) and \( 0 < a < b < \infty \). There is a constant \( c_{2k} > 0 \) such that uniformly for  
	\[ 
		\frac{c_{2k}}{(\log T)^{\frac{1}{2k}} \log \log T} \le \Delta = \mathsf{o}(1),
	\]
	we have
	\[ 
		\int_{aT}^{bT} |\zeta(\tfrac{1}{2} + \mathsf{i}t + \Delta)|^{-2k} \,\mathrm{d}t \ll T (\log T)^{k^2}.
	\]
\end{lemma}

\begin{proof}
	This is \cite[Theorem 1.3]{2026BuiFloreaHeycock} after covering \( [aT,bT] \) by dyadic intervals.
\end{proof}

The range of shifts in \Cref{lem:negative zeta moment bound} is widened by taking \( k \) as small as possible. To take advantage of this in our proof of \Cref{2/2 ratio theorem}, we will need accompanying bounds for shifted positive moments of zeta where the exponent is as \textit{large} as possible. Regarding the shift, the work of Chandee \cite{2011Chandee} suggests that uniformly for \( \Re \alpha \ge 0 \), the \( (2k) \)\textsuperscript{th} moment of \( |\zeta(\frac{1}{2}+\mathsf{i}t+\alpha)| \) should be of size \( \asymp T \min(\log T, \frac{1}{\Re \alpha})^{k^2} \), but the weaker bound \( \ll T (\log T)^{k^2} \) will suffice for our purposes. This has been obtained for \( k=2 \) by Hardy and Littlewood \cite{1923HardyLittlewood} applying their approximate functional equation in the critical strip; below we present an derivation for all \( k \) based on the selfsame bound on the critical line.

\begin{lemma} \label{lem:shifted fourth moment bound}
	Fix \( 0 < a < b < \infty \) and \( k \ge 0 \). Assume that
	\begin{equation} \label{eq:2k-th moment upper bound}
		\int_T^{2T} |\zeta(\tfrac{1}{2} + \mathsf{i}t)|^{2k}  \,\mathrm{d}t \ll T (\log T)^{k^2}
	\end{equation}
	for all \( T \ge 2 \). Then uniformly for a shift \( \alpha = \alpha(T) \) with \( |\Re \alpha| \le \frac{1}{4} \) and \( |\Im \alpha| \le \frac{a}{2}T \), we have
	\[ 
		\int_{aT}^{bT} |\zeta(\tfrac{1}{2} + \mathsf{i}t + \alpha)|^{2k} \,\mathrm{d}t \ll T^{1-2k \min(0,\Re \alpha)} (\log T)^{k^2}.
	\]
\end{lemma}

We recall that \eqref{eq:2k-th moment upper bound} has been established on RH by Harper \cite{2013Harper}, following the nearly tight bound \( \ll T (\log T)^{k^2+\varepsilon} \) of Soundararajan \cite{2009Soundararajan}. The bound is unconditional for \( 0 \le k \le 2 \) \cite{2019HeapRadziwillSoundararajan}.

\begin{proof}
	By the functional equation \( \zeta(s) = \chi(s) \zeta(1-s) \) and Stirling approximation \( \chi(s) \ll (\frac{|t|}{2\pi})^{\frac{1}{2}-\sigma} \) (see \eqref{eq:stirling formula for chi}), we reduce to the case \( \Re \alpha \ge 0 \). Also, by a change of variables we may assume \( \alpha \ge 0 \) is real. Finally, the case \( k=0 \) is trivial so we assume \( k>0 \).

	Consider the function
	\[
		H(s) \coloneqq \frac{s-1}{s+1} \zeta(s) \exp \biggl( \frac{s^2}{T^2} \biggr)
	\]
	which turns \( \zeta(s) \) into an analytic function on \( 0 < \Re s < 2 \) that rapidly decays in the vertical strip. Note that \( |\frac{s-1}{s+1}\exp (\frac{s^2}{T^2})| \gg 1 \) for \( s = \frac{1}{2} + \mathsf{i}t +\alpha \) with \( t \in [aT, bT] \), and \( |\frac{s-1}{s+1} \exp (\frac{s^2}{T^2})| \ll \exp(-\frac{t^2}{T^2}) \) for \( s = \frac{1}{2} +\mathsf{i}t \) and all \( t \in \mathbb{R} \). The lower bound gives 
	\[ 
		\int_{aT}^{bT} |\zeta(\tfrac{1}{2}+\mathsf{i}t+\alpha)|^{2k} \,\mathrm{d}t \ll \int_\mathbb{R} |H(\tfrac{1}{2}+\mathsf{i}t+\alpha)|^{2k} \,\mathrm{d}t,
	\]
	while for \( n=1,2,\dots \) the upper bound to \( H \) and the upper bound \eqref{eq:2k-th moment upper bound} together yield
	\[ 
		\begin{aligned}
		\int_{2^{n-1} T}^{2^{n} T} |H(\tfrac{1}{2}+\mathsf{i}t)|^{2k} \,\mathrm{d}t 
		&\ll \mathsf{e}^{-2k \cdot 4^{n-1}} \int_{2^{n-1}T}^{2^{n}T} |\zeta(\tfrac{1}{2} +\mathsf{i}t)|^{2k} \,\mathrm{d}t \\
		&\ll \mathsf{e}^{-2k \cdot 4^{n-1}} 2^n (n+1)^{k^2}  T (\log T)^{k^2}.
		\end{aligned}
	\]
	Summing over all dyadic intervals \( [-2^n T, -2^{n-1} T] \), \( [2^{n-1} T, 2^n T] \) as well as \( [-T,T] \) gives \( \int_\mathbb{R} |H(\frac{1}{2}+\mathsf{i}t)|^{2k} \,\mathrm{d}t \ll T (\log T)^{k^2} \) overall. 

	We trivially have \( \int_\mathbb{R} |H(\frac{3}{2}+\mathsf{i}t)|^{2k} \,\mathrm{d}t \ll T  \). The \( L^{2k} \) convexity bound of Hardy, Ingham, and P\'olya \cite[Theorem 7]{1927HardyInghamPolya} (a precursor to Gabriel's convexity theorem) now yields
	\[ 
		\begin{aligned}
		\int_\mathbb{R} |H(\tfrac{1}{2}+\mathsf{i}t+\alpha)|^{2k}\,\mathrm{d}t 
		&\ll (T (\log T)^{k^2})^{1-\alpha} T^{\alpha} = T (\log T)^{k^2(1-\alpha)} \\ 
		&\ll T (\log T)^{k^2}.
		\end{aligned}
	\]
	This establishes the Lemma.
\end{proof}

We conclude by recalling some Stirling estimates that are applied in \Cref{sec:zeta moment double twist}. Here we include the full asymptotics, but our work will only require first-order approximations. The asymptotic expansion of \( \Gamma(s+a) \) is derived in \cite[Section 13.6]{1996WhittakerWatson}. We have
\begin{equation} \label{eq:asymptotic expansion of shifted gamma}
	\log \Gamma(s+a) \sim \biggl(s + a - \frac{1}{2}\biggr) \log s - s + \frac{1}{2} \log (2\pi) + \sum_{n=1}^\infty \frac{(-1)^{n+1} B_{n+1}(a)}{n(n+1) s^n},
\end{equation}
where \( B_{n+1}(a) \) is the Bernoulli polynomial of degree \( n+1 \) evaluated at \( a \). Subtracting the \( a=0 \) case and exponentiating yields the first-order approximation \begin{equation} \label{eq:stirling ratio}
	\begin{aligned}
		\frac{\Gamma(s+a)}{\Gamma(s)} 
		&= s^a \biggl(1 + \mathsf{O} \biggl(\frac{|a|^2 + |a|}{|s|}\biggr)\biggr) \\
		&= (\mathsf{i} \Im s)^a \biggl(1 + \mathsf{O} \biggl(\frac{|a|^2+|a| (1+|\Re s|)}{|\Im s|}\biggr)\biggr).
	\end{aligned}
\end{equation}
The full asymptotic expansion of this ratio was first described by Erd\'elyi and Tricomi \cite{1951ErdelyiTricomi}. The first estimate in \eqref{eq:stirling ratio} holds for large \( |s| \) uniformly in \( |\arg s| < \pi - \varepsilon \) and complex \( a = \mathsf{o}(|s|^{1/2}) \), while the second holds for \( |\Im s| \to \infty \) uniformly in \( a = \mathsf{o}(|\Im s|^{1/2})  \) and \( a(1+|\Re s|) = \mathsf{o}(\Im s) \). The application of \eqref{eq:asymptotic expansion of shifted gamma} to
\[ 
	\chi(s) = \frac{\zeta(s)}{\zeta(1-s)} =\pi^{-\frac{1}{2}+s} \frac{\Gamma(\frac{1-s}{2})}{\Gamma(\frac{s}{2})} = \frac{(2\pi)^s \mathsf{e}^{\mathsf{i} \operatorname{sgn}(t)\pi s/2}}{\Gamma(s)} ( 1 + \mathsf{O}(\mathsf{e}^{-\pi |t|}))
\]
yields the familiar Stirling formula
\begin{equation}  \label{eq:stirling formula for chi}
	\begin{aligned}
	\log \chi ( \tfrac{1}{2} + a + \mathsf{i}t) 
	&\sim -a \log \frac{|t|}{2\pi} + \mathsf{i} \biggl(\operatorname{sgn}(t) \frac{\pi}{4} + t - t \log \frac{|t|}{2\pi}\biggr) \\ 
	&\qquad \qquad + \sum_{n=1}^\infty \frac{\mathsf{i}^n B_{n+1}(\frac{1}{2}+a)}{n(n+1) t^n}.
	\end{aligned}
\end{equation}
Taking the first \( N-1 \) terms in the asymptotic series provides an asymptotic formula for complex \( a = \mathsf{o}(|t|^{1-1/N}) \).

%% file: R.tex
\section{Computation of \texorpdfstring{\( R \)}{R}} \label{sec:R computation}

\subsection{Setup}

In this section we prove \Cref{2/2 ratio theorem}. Given the compactly supported smooth function \( \phi : (0,\infty) \to \mathbb{C} \), we fix \( 0 < a < b < \infty \) so that \( [a,b] \) contains the support of \( \phi \). We also fix a parameter \( 0 < \theta < \frac{1}{2} \) for the length of a Dirichlet polynomial, defined as follows. Consider the integral
\[ 
	\frac{1}{2 \pi \mathsf{i} }\int_{1-\frac{a}{2}\mathsf{i}T}^{1+\frac{a}{2} \mathsf{i}T} \frac{G(z)}{\zeta(\tfrac{1}{2} + \mathsf{i}t+\gamma+z)} T^{\theta z} \,\mathrm{d}z.
\]
For \( \gamma > -1/2 \) we may expand \( \zeta(\tfrac{1}{2} + \mathsf{i}t+\gamma+z)^{-1} \) in series and integrate term-by-term. On the other hand, shifting the contour across \( \Re z = 0  \) picks up the residue \( \zeta(\frac{1}{2} + \mathsf{i}t + \gamma)^{-1} \) at \( z=0 \). To optimize the error term in \Cref{2/2 ratio theorem}, we shift as far as \( \Re z = -(1-\varepsilon)\gamma \). We get
\[ 
	\frac{1}{\zeta(\tfrac{1}{2} + \mathsf{i}t+\gamma)} = A_\gamma(\tfrac{1}{2} + \mathsf{i}t)  + I_\gamma(\tfrac{1}{2} + \mathsf{i}t) + \mathcal{E}_\gamma(\tfrac{1}{2} + \mathsf{i}t)
\]

where
	\begin{align} 
		W(x) &\coloneqq \frac{1}{2 \pi \mathsf{i}} \int_{1-\frac{a}{2}\mathsf{i}T}^{1+\frac{a}{2}\mathsf{i}T} G(z) x^{-z} \,\mathrm{d}z, \label{W definition} \\
		A_\Delta(\tfrac{1}{2} + \mathsf{i}t) &\coloneqq \sum_{m=1}^\infty \frac{\mu(m)}{m^{\frac{1}{2}+\mathsf{i}t+\Delta}} W \biggl(\frac{m}{T^\theta}\biggr), \label{definition of ADelta} \\
		I_\Delta(\tfrac{1}{2} + \mathsf{i}t) &\coloneqq -\frac{1}{2 \pi \mathsf{i}} \int_{-(1-\varepsilon)\Delta-\frac{a}{2} \mathsf{i}T}^{-(1-\varepsilon)\Delta+ \frac{a}{2}\mathsf{i}T} \frac{G(z)}{\zeta(\tfrac{1}{2} + \mathsf{i}t+\Delta+z)} T^{\theta z} \,\mathrm{d}z, \label{definition of IDelta}
		\\
		\mathcal{E}_{\Delta}(\tfrac{1}{2} + \mathsf{i}t) &\coloneqq 
		\begin{gathered}[t]
		\frac{1}{2 \pi \mathsf{i}} \int_{1+\frac{a}{2}\mathsf{i}T }^{-(1-\varepsilon)\Delta + \frac{a}{2} \mathsf{i} T} \frac{G(z)}{\zeta(\tfrac{1}{2} + \mathsf{i}t+\Delta+z)} T^{\theta z} \,\mathrm{d}z \\
		+ \frac{1}{2\pi \mathsf{i}} \int_{-(1-\varepsilon)\Delta-\frac{a}{2} \mathsf{i}T}^{1-\frac{a}{2} \mathsf{i}T} \frac{G(z)}{\zeta(\tfrac{1}{2} + \mathsf{i}t+\Delta+z)} T^{\theta z} \,\mathrm{d}z. 
		\end{gathered}
	 \label{definition of EDelta}
	\end{align} 

	The kernel \( W \), a truncation of the \( W_\infty \) from \eqref{Winf Mellin integral}, satisfies similar estimates: shifting to \( \Re z = \pm C \) yields
\begin{equation} \label{upper bound for W}
	\begin{aligned}
	W(x) &= 1 + \mathsf{O}(x^C) + \mathsf{O}(g(\tfrac{a}{2}T) x^{-1}) & \text{for } x < 1; \\
	W(x) &\ll x^{-C} + g(\tfrac{a}{2}T) x^{-1} & \text{for } x \ge 1.
	\end{aligned}
\end{equation} 
The utility of \( W \) over \( W_\infty \) lies in us only needing to control the reciprocal zeta factors in \eqref{definition of IDelta} and \eqref{definition of EDelta} up to height \( \asymp T \).

The factor \( \zeta(\tfrac{1}{2} - \mathsf{i}t + \delta)^{-1} \) in \eqref{definition of 2/2 moment} is similarly decomposed. We arrive at
\begin{equation} \label{eq:R after truncated Dirichlet series}
	\begin{aligned} 
		R &={} \int_\mathbb{R} \zeta(\tfrac{1}{2} + \mathsf{i}t+\alpha) \zeta(\tfrac{1}{2} - \mathsf{i}t+\beta) \\ 
		  & \qquad \times [A_\gamma(\tfrac{1}{2}+\mathsf{i}t) + I_\gamma(\tfrac{1}{2}+\mathsf{i}t) + \mathcal{E}_\gamma(\tfrac{1}{2} + \mathsf{i}t)] \\
		  &	\qquad \times [A_\delta(\tfrac{1}{2}-\mathsf{i}t) + I_\delta(\tfrac{1}{2}-\mathsf{i}t) + \mathcal{E}_\delta(\tfrac{1}{2} - \mathsf{i}t)] \times \phi \biggl(\frac{t}{T}\biggr) \,\mathrm{d}t.
	\end{aligned}
\end{equation}
The main term arises from the factor \( \zeta(\frac{1}{2} + \mathsf{i}t + \alpha) \zeta(\frac{1}{2} - \mathsf{i}t + \beta) A_\gamma(\frac{1}{2} + \mathsf{i}t) A_\delta(\frac{1}{2} - \mathsf{i}t) \), which we integrate via \Cref{cor:second moment double twist}. Write the error term in the corollary as \( \mathcal{E} = \mathcal{E}_1 + \mathcal{E}_2 \). The first piece satisfies
\[ 
	\begin{aligned}
		\mathcal{E}_1 \ll T^{\frac{1}{2}+\varepsilon} \sum_{hk \le T^{1-\varepsilon}} \frac{|W(h/T^\theta) W(k/T^\theta)|}{(hk)^{\frac{1}{2}}} 
		&\ll T^{\frac{1}{2}+\varepsilon} \biggl(\sum_{h=1}^\infty \frac{|W (h/T^\theta)|}{h^{\frac{1}{2}}}\biggr)^{2}.
	\end{aligned} 
\]
Splitting the sum at \( h=T^{\theta+\varepsilon} \) and applying \eqref{upper bound for W}, \eqref{g assumptions} shows that the sum is \( \ll T^{\frac{\theta}{2}+\varepsilon} + T^{-C}  \), so \( \mathcal{E}_1 \ll T^{\frac{1}{2}+\theta+\varepsilon} \). The second error term is
\[ 
	\mathcal{E}_2 \ll T^{1+\varepsilon} \times \biggl(\sum_{h \ge T^{1/2-\varepsilon}} \frac{|W(h/T^\theta)|}{h^{\frac{1}{2}}}\biggr)	 \times \biggl( \sum_{k=1}^\infty \frac{|W(k/T^\theta)|}{k^{\frac{1}{2}}} \biggr).
\]
For \( \varepsilon \) small enough so that \( \theta+\varepsilon < \frac{1}{2}-\varepsilon \), we apply the second bound for \( W \) in \eqref{upper bound for W} to see that the sum over \( h \) is
\[ 
	\ll \sum_{h \ge T^{1/2-\varepsilon}} \frac{(\frac{T^\theta}{h})^C + g(\frac{a}{2}T) \frac{T^\theta}{h}}{h^{\frac{1}{2}}},
\]
and this is \( \ll T^{-C} \) upon observing \eqref{g assumptions} and relabeling. The other factors in \( \mathcal{E}_2 \) contribute \( \ll T^{\mathsf{O}(1)} \), so \( \mathcal{E}_2 \ll T^{-C} \) overall. We finally arrive at
\begin{equation} \label{eq:main term via twisted shifted second moment}
	\int_\mathbb{R} \zeta(\tfrac{1}{2}+\mathsf{i}t+\alpha) \zeta(\tfrac{1}{2}-\mathsf{i}t +\beta) A_\gamma(\tfrac{1}{2}+\mathsf{i}t) A_\delta(\tfrac{1}{2}-\mathsf{i}t) \phi \biggl(\frac{t}{T}\biggr) \,\mathrm{d}t = M + \mathsf{O}(T^{\frac{1}{2}+\theta+\varepsilon}),
\end{equation}
where
\begin{equation} \label{eq:main term as double Dirichlet series M}
	M = T \sum_{h,k=1}^\infty \frac{\mu(h) \mu(k) (h,k)^{1+\alpha+\beta}}{h^{1+\alpha+\delta} k^{1+\beta+\gamma}}  W \biggl(\frac{h}{T^\theta}\biggr) W \biggl(\frac{k}{T^\theta}\biggr) F \biggl(\frac{T(h,k)^2}{2\pi hk};\alpha+\beta\biggr).
\end{equation}
The error term in \eqref{eq:main term via twisted shifted second moment} is absorbed into \( \mathcal{E}_0 \), as the latter is of the form \( \mathsf{O}(T^{1-\mathsf{o}(1)}) \). We also note at this point that \( |W(x) - W_\infty(x)| \ll x^{-1} \int_{|y| \ge \frac{a}{2}T} g(y) \,\mathrm{d}y \ll x^{-1} T^{-C} \), so the difference got by replacing the \( W \)'s with \( W_\infty \) is
\[ 
	\begin{aligned}
	& \biggl|W \biggl(\frac{h}{T^\theta}\biggr) W \biggl(\frac{k}{T^\theta}\biggr) - W_\infty \biggl(\frac{h}{T^\theta}\biggr) W_\infty \biggl(\frac{k}{T^\theta}\biggr)\biggr| \\
	&\qquad \le \biggl|W \biggl(\frac{h}{T^\theta}\biggr)\biggr| \times \biggl|W \biggl(\frac{k}{T^\theta}\biggr) - W_\infty \biggl(\frac{k}{T^\theta}\biggr) \biggr| \\
	&\qquad \qquad +  \biggl|W_\infty \biggl(\frac{k}{T^\theta}\biggr)\biggr|\times \biggl|W \biggl(\frac{h}{T^\theta}\biggr) - W_\infty \biggl(\frac{h}{T^\theta}\biggr)\biggr|\\
	&\qquad \ll T^{-C} \frac{T^{2\theta}}{hk}.
	\end{aligned}
\]
Since \( F(\frac{T(h,k)^2}{2\pi hk};\alpha+\beta) \ll T \), we deduce that \eqref{eq:main term as double Dirichlet series M} holds with \( W_\infty \) in place of \( W \) up to an addition of \( \mathsf{O}(T^{-C}) \). 

We defer the evaluation of \( M \) to \Cref{sec:main term evaluation} and now discuss the absorption of the remaining terms in \eqref{eq:R after truncated Dirichlet series} into the error term of \Cref{2/2 ratio theorem}. Bounding the integrals in \eqref{definition of EDelta} trivially gives
\begin{equation*}
	\begin{aligned}
		\mathcal{E}_\Delta(\tfrac{1}{2} \pm \mathsf{i}t)
		&\ll \max_{\substack{\Im z = \pm \frac{a}{2}T \\ -(1-\varepsilon) \Delta \le \Re z \le 1}} \biggl|\frac{G(z)}{\zeta(\tfrac{1}{2} \pm\mathsf{i}t + \Delta + z)} T^{\theta z}\biggr| \\
		&\ll g(\tfrac{a}{2}T) T^\theta  \max_{\varepsilon\Delta \le \sigma \le 1+\Delta} \frac{1}{|\zeta(\tfrac{1}{2} + \sigma + \mathsf{i}(t \pm \frac{a}{2}T))|}.
	\end{aligned}
\end{equation*}
The shift condition in \Cref{pointwise bound for zeta} is more permissive than condition \eqref{eq:ratio theorem denominator shift condition}, so the Lemma (with \( \varepsilon \Delta \) in place of \( \Delta \)) applies to bound the maximum by \( T^{\mathsf{O}(1)} \) for \( \Delta = \gamma,\delta \), whence \( \mathcal{E}_\Delta(\tfrac{1}{2} \pm \mathsf{i}t) \ll_C T^{-C} \) for all \( C > 0 \) on RH. Thus the contribution of the terms in \eqref{eq:R after truncated Dirichlet series} containing \( \mathcal{E}_\gamma \) or \( \mathcal{E}_\delta \) is negligible, leaving us to bound the three integrals

\begin{equation} \label{remaining error bound for R}
	\begin{aligned}
		\int_\mathbb{R} \zeta(\tfrac{1}{2} + \mathsf{i}t+\alpha) \zeta(\tfrac{1}{2}-\mathsf{i}t+\beta) A_\gamma(\tfrac{1}{2} + \mathsf{i}t) I_\delta(\tfrac{1}{2}-\mathsf{i}t) \phi \biggl(\frac{t}{T}\biggr) \,\mathrm{d}t, \\
		\int_\mathbb{R} \zeta(\tfrac{1}{2} + \mathsf{i}t+\alpha) \zeta(\tfrac{1}{2}-\mathsf{i}t+\beta) I_\gamma(\tfrac{1}{2} + \mathsf{i}t) A_\delta(\tfrac{1}{2}-\mathsf{i}t) \phi \biggl(\frac{t}{T}\biggr) \,\mathrm{d}t, \\
		\int_\mathbb{R} \zeta(\tfrac{1}{2} + \mathsf{i}t+\alpha) \zeta(\tfrac{1}{2}-\mathsf{i}t+\beta) I_\gamma(\tfrac{1}{2} + \mathsf{i}t) I_\delta(\tfrac{1}{2}-\mathsf{i}t) \phi \biggl(\frac{t}{T}\biggr) \,\mathrm{d}t.
	\end{aligned} 
\end{equation}
In light of \Cref{lem:shifted fourth moment bound}, we can control these integrals via the moments of \( I_\Delta \) and \( A_\Delta \). These are dealt with in Sections \ref{sec:bound for IDelta} and \ref{sec:bound for ADelta}, and we conclude with the bound for \( \mathcal{E}_0 \) in \Cref{sec:bound for E0}.

\subsection{Evaluation of \texorpdfstring{\( M \)}{M}, the main term} \label{sec:main term evaluation}

Since the Möbius coefficients of \( M \) in \eqref{eq:main term as double Dirichlet series M} are oscillating, we can get a sharper representation of the main term by opening \( W \) and \( F \) as their integral definitions and moving the sums over \( h \) and \( k \) inside. To this end we recall the definition of \( ZA \) from \eqref{eq:zeta ratio Z in ratios conjecture} and \eqref{eq:Euler product A in ratios conjecture} and observe that the sum in \eqref{eq:main term as double Dirichlet series M} without \( W \) or \( F \) satisfies
\[ 
	\zeta(1+\alpha+\beta) \sum_{h,k=1}^\infty \frac{\mu(h) \mu(k) (h,k)^{1+\alpha+\beta}}{h^{1+\alpha+\delta} k^{1+\beta+\gamma}} = ZA(\alpha,\beta,\gamma,\delta),
\]
as readily verified by comparing Euler products. So \eqref{eq:main term as double Dirichlet series M} (with the remarks following it) together with \eqref{Winf Mellin integral}, \eqref{eq:definition of kernel F} yield the triple integral representation
\begin{multline*}
	M = T \fint_{(1)} \biggl(\frac{1}{w}+\frac{1}{w+\alpha+\beta}\biggr) \widetilde{\phi}(1+w) \biggl(\frac{T}{2\pi}\biggr)^{w} \fint_{(1)} \fint_{(1)} G(z_1) G(z_2) T^{\theta(z_1+z_2)}  \\
	\times ZA(\alpha+w,\beta+w,\gamma+z_1,\delta+z_2) \,\mathrm{d}z_1 \,\mathrm{d}z_2 \,\mathrm{d}w + \mathsf{O}(T^{-C}).
\end{multline*}
The order of integration is flexible since \( G \) and \( \widetilde{\phi} \) are rapidly decaying. For large \( C>1 \), we shift the inner contours right to \( \Re z_1 = \Re z_2 = C \), encountering no poles. Then we shift the \( w \)-contour left to \( \Re w = -C+1 \). Here \( ZA \) is analytic through this shift except for the factor of \( \zeta(1+2w+\alpha+\beta) \) in \( Z \), but the pole at \( w =  -\frac{\alpha+\beta}{2} \) here is canceled by the zero of \( \frac{1}{w} + \frac{1}{w+\alpha+\beta} \). So the only poles crossed are at \( w=0 \) and \( w=-(\alpha+\beta) \); the sum of the residues is \( T G(z_1) G(z_2) T^{\theta(z_1+z_2)} \) times \( \mathcal{M}(\alpha,\beta,\gamma+z_1,\delta+z_2) \) with \( \mathcal{M} \) defined by \eqref{eq:definition of main term leading order calM}.

By the rapid decay of \( \widetilde{\phi} \) and \( G \), and the polynomial growth of \( ZA \), the integral on the new line is simply bounded by the power of \( T \), namely \( T^{1+(-C+1)+2\theta C} = T^{2+(2\theta-1)C} \). We have \( \theta < \frac{1}{2} \), so a relabeling of \( C \) gives 
\[ 
	M = T \fint_{(1)} \fint_{(1)} G(z_1) G(z_2) T^{\theta(z_1+z_2)} \mathcal{M}(\alpha,\beta,\gamma+z_1, \delta+z_2) \,\mathrm{d}z_1 \,\mathrm{d}z_2 + \mathsf{O}(T^{-C}).
\]
Shifting the contours across \( (z_1,z_2) = (0,0) \) will produce the main term of \Cref{2/2 ratio theorem}. We would like to shift left far enough to have residual integrals absorbed by the bound in \eqref{remaining error bound for R} while avoiding the other poles of \( \zeta(1+\gamma+\delta+z_1+z_2) \) in \( \mathcal{M} \). For the remainder of this section, let \( \Delta \) refer to the minimum between \( \gamma \) and \( \delta \). A serviceable strategy is to first shift to \( \Re z_1 = - \frac{3}{2} \Delta \), then shift to \( \Re z_2 = -\frac{3}{2} \Delta \) for the main term and to \( \Re z_2 = +\frac{1}{4} \Delta \) for the residual integral. On the new contours the arguments to the zeta factors in the \( Z \)'s have real parts \( 1 + \mathsf{o}(1) \). On RH\footnote{Of course it would suffice to assume zeta has no zeros in \( \Re s > 1-\varepsilon \).} we encounter no poles, so this yields \( M = T \cdot \mathcal{M}(\alpha,\beta,\gamma,\delta) + \mathcal{E}_3 + \mathcal{E}_4 + \mathsf{O}(T^{-C}) \) where
\[ 
	\begin{gathered}
		\mathcal{E}_3 = T \fint_{(-\frac{3}{2} \Delta)} G(z_2) T^{\theta z_2} \mathcal{M}(\alpha,\beta,\gamma, \delta+z_2) \,\mathrm{d}z_2, \\
		\mathcal{E}_4 = T \fint_{(+\frac{1}{4}\Delta)} \fint_{(-\frac{3}{2}\Delta)} G(z_1) G(z_2) T^{\theta(z_1+z_2)} \mathcal{M}(\alpha,\beta,\gamma+z_1,\delta+z_2) \,\mathrm{d}z_1 \,\mathrm{d}z_2.
	\end{gathered} 
\]
Uniformly for \( |\alpha+\beta| \ge (\log T)^{-1} \), we bound each term in \eqref{eq:definition of main term leading order calM} to get
\begin{equation} \label{eq:bound for calM}
	\mathcal{M}(\alpha,\beta,\gamma+z_1,\delta + z_2) \ll \frac{1}{\Delta} \max(1, T^{-\Re(\alpha+\beta)}) (\log T) (1+|\Im z_1|)^\varepsilon (1+|\Im z_2|)^\varepsilon.
\end{equation}
The last two factors again rely on RH, being bounds for the reciprocal zeta factors near the \( 1 \)-line. The poles at \( \alpha=-\beta \) between \( \zeta(1+\alpha+\beta) \) and \( \zeta(1-\alpha-\beta) \) in the factors of \( Z \) cancel out, so the same estimate holds for all \( \alpha,\beta = \mathsf{o}(1) \), per the maximum principle. So \( \mathcal{E}_3 \) is bounded as
\[
		\mathcal{E}_3 \ll T^{1-\frac{3}{2}\theta \Delta} \times \frac{1}{\Delta^2}\max(1, T^{-\Re(\alpha+\beta)}) (\log T).
\]
For any \( \theta > 0 \), the power \( T^{\frac{3}{2}\theta \Delta} \) dominates \( \Delta^{-2} \log T \), e.g. by the inequality \( \log T^{\theta \Delta} = \theta \Delta \log T \gg \theta (\log T)^{\frac{1}{2}+\varepsilon} \). So we can absorb the latter into the former with a slight change of the exponent:
\[ 
	\mathcal{E}_3 \ll T^{1-(\frac{3}{2}-\varepsilon)\theta \Delta}  \times \max(1, T^{-\Re (\alpha+\beta)}).
\]

A similar bound holds for \( \mathcal{E}_4 \) and we conclude that
\[ 
	M = T \cdot \mathcal{M}(\alpha,\beta,\gamma,\delta) + \mathsf{O}(T^{1-(\frac{5}{4}-\varepsilon)\theta \min(\gamma,\delta)} \times \max(1, T^{-\Re(\alpha,\beta)})).
\]
The power of \( T \) here is smaller than the \( T^{1-(1-\varepsilon) \theta\min(\gamma,\delta)} \times T^{-\min(0,\Re \alpha)-\min(0,\Re \beta)} \) in the error term of \eqref{remaining error bound for R}, as desired.

\subsection{Bound for \texorpdfstring{\( I_\Delta \)}{I\_Δ}} \label{sec:bound for IDelta}

Here we bound the \( (2k) \)\textsuperscript{th} moment of \( I_\Delta \) for any \( k > \frac{1}{2} \) and in the shift range \( c_{2k} [ (\log T)^{\frac{1}{2k}} (\log \log T)]^{-1} \le \varepsilon \Delta = \mathsf{o}(1) \) of \Cref{lem:negative zeta moment bound}. This parallels the computation of \cite[Section 8]{2024BuiFlorea}. We first ignore the oscillation in \eqref{definition of IDelta}, giving
\[ 
		I_\Delta(\tfrac{1}{2} \pm \mathsf{i}t) 
	\ll \frac{T^{-(1-\varepsilon)\theta \Delta}}{\Delta} \int_{-\frac{a}{2}T}^{\frac{a}{2}T} \frac{g(y)}{|\zeta(\tfrac{1}{2} + \varepsilon\Delta + \mathsf{i}(\pm t+y))|} \,\mathrm{d}y.
\]
We apply Hölder's inequality to the integral by factoring the integrand as \( g(y)^{1/2} \times g(y)^{1/2}/|\zeta(\frac{1}{2}+ \varepsilon \Delta + \mathsf{i} (\pm t + y))|  \). By \eqref{g assumptions}, the \( L^p \) norm of \( g(y)^{1/2} \) is uniformly bounded over all \( p \in [1,\infty] \). It follows that
\[ 
	\int_{-\frac{a}{2}T}^{\frac{a}{2}T} \frac{g(y)}{| \zeta(\frac{1}{2} + \varepsilon \Delta + \mathsf{i}(\pm t+y))| } \,\mathrm{d}y \ll \biggl(\int_{-\frac{a}{2}T}^{\frac{a}{2}T} g(y)^{k}|\zeta(\tfrac{1}{2} + \varepsilon \Delta + \mathsf{i}(\pm t+y))|^{-2k} \,\mathrm{d}y \biggr)^{\frac{1}{2k}},
\]
where the implicit constant depends only on \( g \).
Now take the \( (2k) \)\textsuperscript{th} power and integrate over \( [aT,bT] \). By \Cref{lem:negative zeta moment bound}, we have on RH that 
\[
	\begin{gathered}
		\begin{aligned}
			\int_{aT}^{bT} |I_\Delta (\tfrac{1}{2} \pm \mathsf{i} t)|^{2k}\,\mathrm{d}t 
		&\ll \frac{T^{- (1-\varepsilon) 2k \theta \Delta }}{\Delta^{2k}} \int_{-\frac{a}{2}T}^{\frac{a}{2}T} \biggl( g(y)^{k}\\
		&\qquad \qquad  \times  \int_{aT}^{bT} |\zeta(\tfrac{1}{2} + \varepsilon \Delta + \mathsf{i} (\pm t+y))|^{-2k} \,\mathrm{d}t \biggr) \,\mathrm{d}y \\
		&\ll \frac{T^{-(1-\varepsilon) 2k \theta \Delta}}{\Delta^{2k}} \times T \times (\log T)^{k^2}.
		\end{aligned}
	\end{gathered}
\]
Now the implicit constant depends also on \( k \). For \( k > 1/2 \), the negative power of \( T \) here dominates \( (\log T)^{k^2} \Delta^{-2k} \). 
So increasing \( \varepsilon \) gives 
\begin{equation} \label{Idelta bound}
	\int_{aT}^{bT} |I_\Delta (\tfrac{1}{2} \pm \mathsf{i}t)|^{2k} \,\mathrm{d}t \ll  T^{1- (1-\varepsilon) 2k \theta \Delta}.
\end{equation}

\subsection{Bound for \texorpdfstring{\( A_\Delta \)}{A\_Δ}} \label{sec:bound for ADelta}

In this section we bound the fourth moment of \( A_\Delta \) for \( 0 < \theta < \frac{1}{2} \) and \( 0 < \Delta = \mathsf{o}(1) \). By the mean value theorem for Dirichlet polynomials \cite[Corollary 3]{1973MontgomeryVaughan},
\begin{equation} \label{eq:mean value theorem for A Delta}
	\int_T^{2T} |A_\Delta (\tfrac{1}{2} \pm \mathsf{i} t)|^4 \,\mathrm{d}t = \sum_{m=1}^\infty |a_m|^2 (T + \mathsf{O}(m))
\end{equation}
where \( a_m \) is the coefficient of \( A_\Delta^2 \), namely
\begin{equation} \label{eq:a_m as mobius sum}
	a_m = \frac{1}{m^{\frac{1}{2}+\Delta}}\sum_{m_1 m_2 = m} \mu(m_1) \mu(m_2) W \biggl(\frac{m_1}{T^\theta}\biggr) W \biggl(\frac{m_2}{T^\theta}\biggr).
\end{equation}
By \( \eqref{upper bound for W} \) with \( C=1 \), the product of \( W \)'s above is
\[ 
	\begin{aligned}
		W \biggl(\frac{m_1}{T^\theta}\biggr) W \biggl(\frac{m_2}{T^\theta}\biggr)&\ll \prod_{i=1,2} \min \biggl( 1 + g(\tfrac{a}{2}T) \frac{T^\theta}{m_i}, \frac{T^\theta}{m_i} + g(\tfrac{a}{2}T) \frac{T^\theta}{m_i}\biggr) \\
		&\ll \prod_{i=1,2} \min \biggl( 1, \frac{T^\theta}{m_i}\biggr) \\
		&\ll \min \biggl(1, \frac{T^{2\theta}}{m} \biggr).
	\end{aligned} 
\]
Bounding the Möbius function trivially thus yields 
\begin{equation}  \label{eq:bound for a_m}
	a_m \ll \frac{d(m)}{m^{1/2+\Delta}} \min\biggl(1, \frac{T^{2\theta}}{m}\biggr).
\end{equation}

We now cover the interval \( [aT,bT] \) by dyadic intervals to apply \eqref{eq:mean value theorem for A Delta}, obtaining for \( \theta < \frac{1}{2} \)
\begin{equation*}
	\begin{aligned}
		& \int_{aT}^{bT} |A_\Delta (\tfrac{1}{2} \pm \mathsf{i}t)|^4 \,\mathrm{d}t \\
		&\quad \ll T \sum_{m \le T^{2\theta}} \frac{d(m)^2}{m^{1+2 \Delta}}  + \sum_{m \le T^{2\theta}} \frac{d(m)^2}{m^{2 \Delta}} + T^{4\theta} \biggl( T \sum_{m > T^{2\theta}} \frac{d(m)^2}{m^{3+2\Delta}} + \sum_{m > T^{2\theta}} \frac{d(m)^2}{m^{2+ 2 \Delta}} \biggr) \\
		&\quad \ll T \sum_{m \le T^{2\theta}} \frac{d(m)^2}{m^{1+2 \Delta}}  + \sum_{m \le T^{2\theta}} \frac{d(m)^2}{m^{2 \Delta}} + T^{1+2\theta} \sum_{m > T^{2\theta}} \frac{d(m)^2}{m^{2+2\Delta}}.
	\end{aligned}
\end{equation*}
The function \( \sum_{m=1}^\infty d(m)^2 m^{-s} = \zeta(s)^4\zeta(2s)^{-1} \) has a pole of order four at \( s=1 \), so for \( \Delta = \mathsf{o}(1) \) the first sum is \( \ll \Delta^{-4} \). A bound respecting the length of this sum is got via Rankin's trick:
\[ 
	\sum_{m \le x} \frac{d(m)^2}{m^{1+\sigma}} \ll \sum_{m=1}^\infty \frac{d(m)^2}{m^{1+1/\log x}} \ll (\log x)^4 \mathrlap{\quad \text{ as } x \to \infty.}
\]
So the first sum is actually \( \ll \min(\log T, \Delta^{-1})^4 \). 
An application of Perron's formula gives \( \sum_{m \le x} d(m)^2 \ll x (\log x)^3 \) and partial summation on this bounds the latter two sums. We end up with
\[ 
	\begin{aligned}
	\int_{aT}^{bT} |A_\Delta (\tfrac{1}{2} \pm \mathsf{i}t)|^4 \,\mathrm{d}t 
	&\ll T \min(\log T, \Delta^{-1})^4 + T^{2\theta(1-2\Delta)} (\log T)^3 \\
	&\qquad + T^{1-4 \theta \Delta} (\log T)^3.
	\end{aligned}
\]
If \( \Delta \le (\log T)^{-1} \) the first term clearly dominates. For \( \Delta > (\log T)^{-1} \) the first term dominates the third for any \( \theta > 0 \) and dominates the second for \( \theta < \frac{1}{2} \). So in both cases, we have
\begin{equation} \label{Adelta bound}
	\int_{aT}^{bT} |A_\Delta (\tfrac{1}{2} \pm \mathsf{i} t)|^4 \,\mathrm{d}t  \ll T \min(\log T, \Delta^{-1})^{4}.
\end{equation}
As an aside we note that this bound is tight, since \eqref{eq:bound for a_m} is essentially achieved for squarefree \( m \). 

\subsection{Conclusion: bound for \texorpdfstring{\(\mathcal{E}_0\)}{ℰ₀}} \label{sec:bound for E0}

The first integral in \eqref{remaining error bound for R} satisfies
\begin{multline*}
	\int_\mathbb{R} \zeta(\tfrac{1}{2}+\mathsf{i}t+\alpha) \zeta(\tfrac{1}{2}-\mathsf{i}t+\beta) A_\gamma(\tfrac{1}{2}+\mathsf{i}t) I_\delta(\tfrac{1}{2}-\mathsf{i}t) \phi \biggl(\frac{t}{T}\biggr) \,\mathrm{d}t \\
	\ll \int_{aT}^{bT} |\zeta(\tfrac{1}{2}+\mathsf{i}t+\alpha) \zeta(\tfrac{1}{2}-\mathsf{i}t+\beta) A_\gamma(\tfrac{1}{2}+\mathsf{i}t) I_\delta(\tfrac{1}{2}-\mathsf{i}t)| \,\mathrm{d}t.
\end{multline*}
We split the right-hand side into four integrals, according to Hölder's inequality with exponents \( (2k,2k,4,\frac{4}{3}+\varepsilon) \) where \( k = k(\varepsilon) \) is chosen sufficiently large. Combining \Cref{lem:negative zeta moment bound}, \Cref{lem:shifted fourth moment bound}, \eqref{Idelta bound} and \eqref{Adelta bound}, we have on RH that for \( \alpha,\beta,\gamma,\delta = \mathsf{o}(1) \), \( \gamma > 0 \) and \( \delta \ge C (\log T)^{-\frac{3}{4}+\varepsilon} \) with large \( C = C(\varepsilon) \), the above is bounded by
\[ 
	\ll T \times T^{-\min(0,\Re \alpha)-\min(0,\Re \beta)} (\log T)^k \times \min(\log T, \gamma^{-1}) \times T^{-(1-\varepsilon)\theta \delta}.
\]
The minimum and logarithm are absorbed into the last power of \( T \) by a relabeling of \( \varepsilon \). A similar bound holds for the second integral of \eqref{remaining error bound for R} by swapping the roles of \( \gamma \) and \( \delta \). For the last integral, we use the Hölder exponents \( (2k,2k,2+\varepsilon,2+\varepsilon)  \) and restrict to \( \gamma,\delta \ge C (\log T)^{-\frac{1}{2}+\varepsilon} \) to arrive at
\begin{equation*} 
	\begin{aligned}
	&\int_\mathbb{R} \zeta(\tfrac{1}{2}+\mathsf{i}t+\alpha) \zeta(\tfrac{1}{2}-\mathsf{i}t+\beta) I_\gamma(\tfrac{1}{2} + \mathsf{i}t) I_\delta(\tfrac{1}{2}-\mathsf{i}t) \phi \biggl(\frac{t}{T}\biggr) \,\mathrm{d}t \\
	&\qquad \qquad \ll T \times T^{- \min(0, \Re \alpha) -\min(0,\Re \beta)} (\log T)^{k}\times T^{(1-\varepsilon)\theta (\gamma+\delta)} \\
	&\qquad \qquad \ll T^{1- 2(1-\varepsilon)\theta \min(\gamma,\delta)}  \times T^{-\min(0,\Re \alpha)-\min(0, \Re \beta)}.
	\end{aligned}
\end{equation*}
The error bound \eqref{eq:2/2 ratio theorem error term E0} of \Cref{2/2 ratio theorem} is now established with the choice \( \theta = \frac{1}{2}-\varepsilon \) and another relabeling of \( \varepsilon \).

%% file: rational_twist_second_moment.tex
\section{The mean square of zeta with rational twist} \label{sec:zeta moment double twist}

In this section we prove \Cref{prop:second moment rational twist}. The case \( k=1 \) has been done by Bettin and Fazzari \cite[Proposition 1.5]{2024BettinFazzari}. They show that there is cancellation between the diagonal and off-diagonal contributions from each part of the approximate functional equation. This is in agreement with the twisted secont moment computation of Bettin, Chandee and Radziwi\l\l\ \cite{2017BettinChandeeRadziwill}, where it is observed that some off-diagonal terms contribute to the main term for longer  Dirichlet polynomials. The off-diagonal analysis of \Cref{sec:twisted shifted off diagonal} is simple due to our restriction to Dirichlet polynomials up to the ``natural'' length.

\subsection{Setup}

The calculus of residues (\cite[Theorem 5.3]{IKANT}) yields the approximate functional equation
\begin{equation} \label{approximate functional equation}
	\zeta \bigl( \tfrac{1}{2} + \mathsf{i} t + \alpha\bigr) \zeta \bigl(\tfrac{1}{2} - \mathsf{i} t + \beta\bigr) = J_{\alpha,\beta}(t) + \chi_{\alpha,\beta}(t) J_{-\beta,-\alpha}(t),
\end{equation}
where
\begin{multline} \label{J residue formula}
	J_{\alpha,\beta} (t)
	= \fint_{(0,1/2-\varepsilon)}\zeta \bigl(\tfrac{1}{2} + \mathsf{i} t + \alpha + w\bigr) \zeta \bigl(\tfrac{1}{2} - \mathsf{i} t + \beta + w \bigr) \pi^{-w} g_{\alpha,\beta}(w,t) G(w) %
	\,\mathrm{d}w  \\
\end{multline}
(recalling the notation \eqref{eq:vertical line integral notation}). Here we have the following byproducts of the functional equation:
\[ 
	\begin{aligned}
		g_{\alpha,\beta}(w,t) 
		 &\coloneqq \frac{\Gamma \biggl(\dfrac{1/2 + \mathsf{i}t + \alpha + w}{2}\biggr)}{\Gamma \biggl(\dfrac{1/2 + \mathsf{i} t + \alpha}{2}\biggr)} \times \frac{\Gamma \biggl(\dfrac{1/2 - \mathsf{i}t + \beta + w}{2}\biggr)}{\Gamma \biggl(\dfrac{1/2 - \mathsf{i} t + \beta}{2}\biggr)},  \\
		\chi_{\alpha,\beta}(t) 
		 &\coloneqq \pi^{\alpha+\beta} \frac{\Gamma \biggl(\dfrac{1/2 - \mathsf{i}t - \alpha }{2}\biggr)}{\Gamma \biggl(\dfrac{1/2 + \mathsf{i} t + \alpha}{2}\biggr)} \times \frac{\Gamma \biggl(\dfrac{1/2 + \mathsf{i}t - \beta}{2}\biggr)}{\Gamma \biggl(\dfrac{1/2 - \mathsf{i} t + \beta}{2}\biggr)}.
	\end{aligned}
\]

We now develop \eqref{approximate functional equation} in series, following the argument of Li and Radziwi\l\l\ \cite[Lemma 4]{2015LiRadziwill}. The rapid decay of \( G \) allows us to restrict the integral to \( w = \mathsf{o}(|t|^{1/2}) \), say, with error \( \ll T^{-C} \). In this range, for \( \alpha,\beta=\mathsf{o}(1) \), the Stirling approximation \eqref{eq:stirling ratio} gives 
\begin{equation} \label{eq:Stirling approximation for g with shift size}
	g_{\alpha,\beta}(w,t) 
	= \biggl(\frac{t}{2}\biggr)^w \biggl[1 + \mathsf{O} \biggl(\frac{1+|w|^2}{t}\biggr) \biggr].
\end{equation} 
We combine this with the convexity bound \( \zeta(\frac{1}{2} + \mathsf{i}t + w) \ll |t|^{1/4+\varepsilon} + |w|^{1/4+\varepsilon} \) to replace the \( g_{\alpha,\beta}(w,t) \) in \eqref{J residue formula} with the first-order approximation \( (t/2)^w \). By fixing \( \Re w = \varepsilon \) in \eqref{J residue formula}, we see that this adds an error term of size \( \mathsf{O}(T^{2(\frac{1}{4}+\varepsilon)-1+\varepsilon}) = \mathsf{O}(T^{-\frac{1}{2}+\varepsilon}) \). Then we re-extend the contour to infinity and move the line of integration to \( \Re w > 1/2 + \varepsilon \). The contribution of both the extension and the residues at \( w= 1/2-\mathsf{i}t-\alpha \), \( w=1/2+\mathsf{i}t-\beta \) are \( \ll T^{-C} \) by the rapid decay of \( G \). On the new contour, we expand the zeta factors into Dirichlet series to obtain
\begin{equation} \label{J simple formula}
		J_{\alpha,\beta}(t) =  \sum_{m,n = 1}^\infty \frac{m^{-\alpha} n^{-\beta}}{\sqrt{mn}} \biggl(\frac{n}{m}\biggr)^{\mathsf{i} t} W_{\infty} \biggl(\frac{2 \pi m n }{t}\biggr) + \mathsf{O}(T^{-\frac{1}{2}+\varepsilon}).
\end{equation}
Using \eqref{J simple formula}, we put \eqref{approximate functional equation} into \eqref{second moment rational twist definition}. The first piece of the approximate functional equation gives
\[ 
	\int_{\mathbb{R}} \biggl(\frac{h}{k}\biggr)^{\mathsf{i} t} J_{\alpha,\beta}(t) \phi \biggl(\frac{t}{T}\biggr) \,\mathrm{d}t 
	= S_{\alpha,\beta}(\phi) + \mathsf{O}(T^{\frac{1}{2}+\varepsilon}),
\]
where
\begin{equation} \label{eq:definition of S}
	S_{\alpha,\beta}(\phi) = \sum_{m,n=1}^\infty \frac{m^{-\alpha} n^{-\beta}}{\sqrt{mn}} \int_\mathbb{R}\biggl(\frac{h n}{k m}\biggr)^{\mathsf{i} t} W_\infty \biggl(\frac{2 \pi m n}{t}\biggr)  \phi \biggl(\frac{t}{T}\biggr) \,\mathrm{d}t.
\end{equation}
For the second term in \eqref{approximate functional equation}, the Stirling estimate \eqref{eq:stirling formula for chi} gives 
\begin{equation} \label{eq:Stirling approximation with shift size}
	\chi_{\alpha,\beta}(t) = \biggl(\frac{|t|}{2\pi}\biggr)^{-\alpha-\beta} \times \biggl(1+ \mathsf{O}\biggl(\frac{1}{t}\biggr)\biggr).
\end{equation}
We also have the trivial bound \( J_{\alpha,\beta}(t) \ll T^{\frac{1}{2}+\varepsilon} \) got by taking \( |(\frac{n}{m})^{\mathsf{i}t}| \le 1 \) in \eqref{J simple formula} and truncating the sum to \( mn \le T^{1+\varepsilon} \). (The contribution from the terms with \( mn > T^{1+\varepsilon} \) is negligible, as shown in \Cref{sec:twisted shifted off diagonal}.) Combining these estimates yields
\begin{multline*}
	\int_\mathbb{R} \biggl(\frac{h}{k}\biggr)^{\mathsf{i} t} \chi_{\alpha,\beta}(t) J_{-\beta,-\alpha}(t) \phi \biggl(\frac{t}{T}\biggr) \,\mathrm{d}t \\
	= \mathsf{O}(T^{\frac{1}{2}+\varepsilon}) + \biggl(\frac{T}{2 \pi}\biggr)^{-\alpha-\beta} \int_\mathbb{R} \biggl(\frac{h}{k}\biggr)^{\mathsf{i} t} J_{-\beta,-\alpha}(t) \biggl(\frac{t}{T}\biggr)^{-\alpha-\beta} \phi \biggl(\frac{t}{T}\biggr) \,\mathrm{d}t.
\end{multline*}
Write \( \phi_{\alpha,\beta}(x) \coloneqq x^{-\alpha-\beta} \phi(x) \). Noting that the Mellin transform of \( \phi_{\alpha,\beta} \) is \( s \mapsto \widetilde{\phi}(s-\alpha-\beta) \) yields
\begin{equation*}
	\int_\mathbb{R} \biggl(\frac{h}{k}\biggr)^{\mathsf{i} t} \chi_{\alpha,\beta}(t) J_{-\beta,-\alpha}(t) \phi \biggl(\frac{t}{T}\biggr) \,\mathrm{d}t = \biggl(\frac{T}{2\pi}\biggr)^{-\alpha-\beta} S_{-\beta,-\alpha}(\phi_{\alpha,\beta}) + \mathsf{O}(T^{\frac{1}{2}+\varepsilon}),
\end{equation*}
so in summary, the twisted mean square admits the formula
\begin{equation} \label{eq:twisted mean square afe formula}
	I_{\alpha,\beta}(h,k) = S_{\alpha,\beta}(\phi) + \biggl(\frac{T}{2\pi}\biggr)^{-\alpha-\beta}S_{-\beta,-\alpha}(\phi_{\alpha,\beta}) + \mathsf{O}(T^{\frac{1}{2}+\varepsilon}).
\end{equation}
In what follows, we decompose \( S \) into the diagonal and off-diagonal sums to write \( S = \mathcal{D} + \mathcal{O} \), and similarly \( (\frac{T}{2\pi})^{-\alpha-\beta} S_{-\beta,-\alpha}(\phi_{\alpha,\beta}) = \widetilde{\mathcal{D}} + \widetilde{\mathcal{O}}\).

\input{diagonal}

\input{off_diagonal}

%% file: diagonal.tex
\subsection{Diagonal contribution} \label{sec:twisted shifted diagonal}

The diagonal terms of \( S = S_{\alpha,\beta}(\phi) \) are given by those \( m \) and \( n \) such that \( hn = km \). For \( (h,k) = 1 \), said terms are parameterized by \( N = m/h = n/k \in \{ 1,2,\dots \} \), giving
\[ 
	\begin{aligned}
		\mathcal{D}
		&= \frac{1}{h^{\frac{1}{2} + \alpha} k^{\frac{1}{2} + \beta}} \sum_{\substack{m,n=1 \\ hn = km}}^{\infty}
		\frac{1}{(m/h)^{\frac{1}{2}+\alpha} (n/k)^{\frac{1}{2} + \beta}} \\
		& \phantom{\frac{1}{h^{\frac{1}{2} + \alpha} k^{\frac{1}{2} + \beta}} \sum_{\substack{m,n=1 \\ hn = km}}^{\infty}} \times \int_{\mathbb{R}} W_\infty \biggl(\frac{2 \pi (m/h)(n/k) hk}{t}\biggr) \phi \biggl(\frac{t}{T}\biggr) \,\mathrm{d}t \\
		&= \frac{1}{h^{\frac{1}{2} + \alpha} k^{\frac{1}{2} + \beta}} \sum_{N=1}^\infty \frac{1}{N^{1+\alpha+\beta}} \int_\mathbb{R} W_\infty \biggl(\frac{2 \pi N^2 hk}{t}\biggr) \phi \biggl(\frac{t}{T}\biggr) \,\mathrm{d}t.
	\end{aligned}
\]
We evaluate the \( t \)-integral by opening \( W_\infty \) as its Mellin integral \eqref{Winf Mellin integral} and reversing the order of integration (permissible because \( G \) and \( \widetilde{\phi} \) are rapidly decaying). Then we put the sum under the integral by noting that for \( \alpha,\beta=\mathsf{o}(1) \), the sum \( \sum_{N=1}^\infty N^{-1-2w-\alpha-\beta} \) converges absolutely in \( \Re w > \varepsilon \). Thus we have
\begin{equation} \label{formula for D}
	\mathcal{D} = \frac{T}{h^{\frac{1}{2} + \alpha} k^{\frac{1}{2} + \beta}}  \fint_{(>\varepsilon)} G(w) \widetilde{\phi}(1+w) \biggl(\frac{T}{2 \pi h k }\biggr)^w \zeta(1 + 2w + \alpha + \beta) \,\mathrm{d}w,
\end{equation}
and upon changing variables and deforming the contour of integration,
\[ 
	\begin{aligned}
		\widetilde{\mathcal{D}} 
		&= 
		\begin{multlined}[t] 
			\biggl(\frac{T}{2\pi}\biggr)^{-\alpha-\beta}\frac{T}{h^{\frac{1}{2} - \beta} k^{\frac{1}{2} - \alpha}}  \fint_{(>\varepsilon)} G(w) \widetilde{\phi}(1+w-\alpha-\beta) \\
				\times \biggl(\frac{T}{2 \pi h k }\biggr)^{w}  \zeta(1+2w-\alpha-\beta) \,\mathrm{d}w
		\end{multlined} \\
		&= 
		\begin{multlined}[t] 
			\frac{T}{h^{\frac{1}{2} + \alpha} k^{\frac{1}{2} + \beta}}  \fint_{(>\varepsilon)} G(w+\alpha+\beta) \widetilde{\phi}(1+w) \\
				\times \biggl(\frac{T}{2 \pi h k }\biggr)^{w} \zeta(1+2w+\alpha+\beta) \,\mathrm{d}w.
		\end{multlined}
	\end{aligned} 
\]
We extract the poles of the integrands by writing
\[
	G_0(w,\alpha,\beta) = \biggl[G(w) - \frac{1}{w} + G(w+\alpha+\beta) - \frac{1}{w+\alpha+\beta}\biggr] \zeta(1+2w+\alpha+\beta).
\]
By the oddness of \( G \) (\Cref{sec:parameters and notation}), \( G_0(w,\alpha,\beta)  \) is an entire function in \( w \) bounded polynomially in vertical strips, uniformly in \( \alpha,\beta =\mathsf{o}(1) \). Then with \( F(x;s) \) defined as in the statement of the Proposition, %
\begin{multline*} 
	\mathcal{D} + \widetilde{\mathcal{D}} - \frac{T}{h^{\frac{1}{2}+\alpha} k^{\frac{1}{2}+\beta}} F \biggl(\frac{T}{2\pi hk};\alpha+\beta\biggr) \\
	= \frac{T}{h^{\frac{1}{2}+\alpha} k^{\frac{1}{2}+\beta}} \fint_{( > \varepsilon)} G_0(w,\alpha,\beta) \widetilde{\phi}(1+w) \biggl(\frac{T}{2 \pi h k}\biggr)^w \,\mathrm{d}w.
\end{multline*}
Shifting to \( \Re w = -\frac{1}{2} \) yields the bound \( \ll (hk)^\varepsilon T^{\frac{1}{2}+\varepsilon} \ll T^{\frac{1}{2}+\varepsilon} \), which is the error term in \Cref{prop:second moment rational twist}. (We can do slightly better by shifting to \( \Re w = -C \), but this would anyway be absorbed into the error term of \eqref{eq:twisted mean square afe formula}.)

%% file: off_diagonal.tex
\subsection{Off-diagonal bound}\label{sec:twisted shifted off diagonal}

To control the off-diagonal terms, we discriminate the terms in \( S \) which always give negligible contribution. These terms arise due to (1) the rapid decay of \( W_\infty \) and (2) the rapid oscillation of \( (\frac{hn}{km})^{\mathsf{i}t} \).

\begin{enumerate}
	\item By \eqref{upper bound to derivatives of Winf}, for any \( \varepsilon > 0 \), the terms in \eqref{J simple formula} with \( mn > T^{1+\varepsilon} \) contribute
	\[ 
		\begin{aligned}
			&\ll T^C \sum_{mn > T^{1+\varepsilon}} \frac{1}{(mn)^{\frac{1}{2}-\varepsilon+C}} \\
			&\ll T^C \int_{1}^\infty \int_{\max(T^{1+\varepsilon}/x, 1)}^\infty \frac{1}{(xy)^{\frac{1}{2}+C}} \,\mathrm{d}y \,\mathrm{d}x \\ 
			&\ll T^{C + (1+\varepsilon)(\tfrac{1}{2}-C)} \log T.
		\end{aligned}
	\]
	This is \( \ll T^{-C} \) upon relabeling. Consequently, the sums in \eqref{J simple formula} and \eqref{eq:definition of S} may be truncated to \( mn \le T^{1+\varepsilon} \) with error \( \ll T^{-C} \).
	\item The case where the integrand is rapidly oscillating is handled as follows. Substitute \( u = t/T \) in the integral in \( S \) and integrate by parts \( j \) times to obtain
	\[ 
		T \biggl(\frac{\mathsf{i}}{T \log (hn/km)}\biggr)^j \int_\mathbb{R} \biggl(\frac{hn}{km}\biggr)^{\mathsf{i} Tu} \partial_u^j \biggl[ W_\infty \biggl(\frac{2\pi mn}{Tu}\biggr) \phi(u) \biggr] \,\mathrm{d}u.
	\]
	We trivially bound \( |(\frac{hn}{km})^{\mathsf{i} T u}| \le 1 \) and differentiate \( \eqref{Winf Mellin integral} \) under the integral to get \( \partial_u^\ell [W_\infty(\tfrac{2 \pi mn}{Tu})] \ll_{\ell} \min(1, (T/(mn))^C) \). So the original integral satisfies
	\begin{multline} \label{eq:oscillatory estimate for integral in S}
		\int_\mathbb{R} \biggl(\frac{hn}{km}\biggr)^{\mathsf{i} t} W_\infty \biggl(\frac{2 \pi m n}{t}\biggr) \phi \biggl(\frac{t}{T}\biggr) \,\mathrm{d}t \\ 
		\ll_{j} T \times \frac{1}{|T \log \frac{hn}{km}|^j} \times \min \biggl( 1, \biggl(\frac{T}{mn}\biggr)^C \biggr).
	\end{multline}
	It follows that for
	\[
		\Delta \coloneqq hn - km
	\]
	and any fixed \( \varepsilon > 0 \), taking \( C \) and \( j \) sufficiently large shows that the terms satisfying \( |\Delta| > km T^{-1+\varepsilon} \) contribute \( \mathsf{O}(T^{-C}) \) to the sum. %
\end{enumerate}

The off-diagonal contribution to \( S \) can be written in the first place as
\[ 
	\begin{aligned}
		\mathcal{O} = \ssum_{m,n = 1 \\ \Delta \neq 0}^\infty  \frac{m^{-\alpha} n^{-\beta}}{\sqrt{mn}} \int_\mathbb{R} \biggl(\frac{h n}{k m}\biggr)^{\mathsf{i} t} W_\infty \biggl(\frac{2 \pi m n}{t}\biggr) \phi \biggl(\frac{t}{T}\biggr) \,\mathrm{d}t.
	\end{aligned} 
\]
In light of the above observations, the sum restricts to \( mn \le T^{1+\varepsilon} \) and \( |\Delta| \le km T^{-1+\varepsilon} \) with negligible error term. In this range of \( m \) and \( n \) the contribution from the shifts is \( m^{-\alpha} n^{-\beta} \ll T^{\varepsilon} \). Also, for such small \( \Delta \) the logarithm is also small, so we elide it by taking \( j=0 \) in \eqref{eq:oscillatory estimate for integral in S}. Altogether we arrive at the bound
\begin{equation}  \label{eq:first upper bound for off diagonal}
	\mathcal{O} 
	\ll T^{-C} + T^{1+\varepsilon} \ssum_{mn \le T^{1+\varepsilon} \\ 1 \le |\Delta| \le km T^{-1+\varepsilon}} \frac{1}{(mn)^{\frac{1}{2}}}.
\end{equation}
In the given ranges of \( m \) and \( \Delta \) we have
\begin{equation} \label{eq:hn km approximate equality and upper bound}
	km = [hkmn(1 + \mathsf{O}(T^{-1+\varepsilon}))]^{\frac{1}{2}} \le 2 (hk)^{\frac{1}{2}} T^{\frac{1}{2}+\varepsilon},
\end{equation}
so the second sum in \eqref{eq:first upper bound for off diagonal} ranges over \( \Delta \) with absolute value no more than \( 2 (hk)^{\frac{1}{2}} T^{-\frac{1}{2}+2\varepsilon} \). Thus the sum is empty for \( hk \le T^{1-5\varepsilon} \). Precisely the same is true for \( \widetilde{\mathcal{O}} \), so combining this with the last bound in \Cref{sec:twisted shifted diagonal} yields \Cref{prop:second moment rational twist}.

%% file: applications2.tex
\section{Application: second moment of the logarithmic derivative} \label{sec:application}

We now briefly deduce \Cref{cor:logarithmic derivative moment} from the asymptotic \( R = T \cdot \mathcal{M}(\alpha,\beta,\gamma,\delta) + \mathcal{E}_0 \) of \Cref{2/2 ratio theorem}. The analyticity of \( R \) and \( \mathcal{M} \) in \( \alpha,\beta \) implies their difference \( \mathcal{E}_0 \) is also analytic, so we can differentiate it at \( \alpha=\gamma \), \( \beta=\delta \) via Cauchy's theorem. For fixed \( \gamma,\delta \) satisfying \eqref{eq:ratio theorem denominator shift condition}, we have analyticity in \( |\alpha-\gamma|,|\beta-\delta| \le 1/\log T \), say. Then the Cauchy theorem integrals are bounded by \( \mathcal{E}_0 \) multiplied by \( (\log T)^2 \), and this logarithm is absorbed by increasing the \( \varepsilon \) in \eqref{eq:2/2 ratio theorem error term E0}. Moreover, the real parts of \( \alpha \) and \( \beta \) are positive in this region, so the factor of \( T^{-\min(0,\Re \alpha)-\min(0, \Re \beta)} \) in \eqref{eq:2/2 ratio theorem error term E0} drops out. This establishes the error term \( \mathcal{E}_0' \) of the Corollary.

As for the main term, write \( \sigma = \gamma + \delta \). An exercise with logarithmic differentiation yields
\begin{equation*} 
	\begin{aligned}
		& \frac{\partial^2 \mathcal{M}}{\partial \alpha \partial \beta}(\gamma,\delta,\gamma,\delta) \\
		&\qquad = \widetilde{\phi}(1) \sum_{n=2}^\infty \frac{\Lambda^2(n)}{n^{1+\sigma}} + \biggl(\frac{T}{2\pi}\biggr)^{-\sigma} \widetilde{\phi}(1-\sigma) \zeta(1-\sigma) \prod_{p} \biggl(1+\frac{1/p^{1+\sigma}-1/p^2}{(1-1/p)^2}\biggr) \\
	& \qquad = \widetilde{\phi}(1) \sum_{n=2}^\infty \frac{\Lambda^2(n)}{n^{1+\sigma}} \\
	& \qquad \qquad + \biggl(\frac{T}{2\pi}\biggr)^{-\sigma} \widetilde{\phi}(1-\sigma) \zeta(1-\sigma)\zeta(1+\sigma)\prod_{p} \biggl(1- \biggl(\frac{1/p^{1+\sigma}-1/p}{1-1/p}\biggr)^2\biggr).
	\end{aligned}
\end{equation*}
The last Euler product converges absolutely down to \( \sigma > -\frac{1}{2} \). Thus the latter summand is \( \ll \sigma^{-2} T^{-\sigma} \ll T^{-(2-\varepsilon) \min(\gamma,\delta)} \). Upon multiplying by \( T \), this is absorbed into \( \mathcal{E}_0' \), and the Corollary follows.

\section{Acknowledgements}

I would like to sincerely thank Alexandra Florea for the many helpful discussions throughout the working of this project. 

\paragraph*{AI disclosure.} Drafts of this paper arose before the proliferation of AI. Since then, Google Gemini has been used to proofread and greatly simplify and extend that early work. The essential improvements are as follows:
\begin{itemize}
	\item I initially attempted to generalize the work of \cite{2024BettinFazzari} to estimate the off-diagonal \( \mathcal{O} \) in \Cref{sec:twisted shifted off diagonal}, but that ended up being quite involved with many inaccuracies littered about. Gemini suggested a more classical-looking estimate, which I distilled into the present \Cref{sec:twisted shifted off diagonal}.
	\item I had written the main term of \Cref{2/2 ratio theorem} in the form \eqref{eq:main term as double Dirichlet series M}, but Gemini suggested the simplification now present in \Cref{sec:main term evaluation}.
	\item At first the lower bound to \( \gamma,\delta \) in \Cref{2/2 ratio theorem} matched the lower bound of \Cref{lem:negative zeta moment bound} \cite[Theorem 1.3]{2026BuiFloreaHeycock}. This was improved after Gemini suggested optimizing the Hölder exponents in \Cref{sec:bound for E0}.
\end{itemize}
All of the exposition here was typed by my hand and I bear full responsibility for its accuracy and clarity.

%% file: library2.bib
@article {2019HeapRadziwillSoundararajan,
    AUTHOR = {Heap, Winston and Radziwi\l\l, Maksym and Soundararajan, K.},
     TITLE = {Sharp upper bounds for fractional moments of the {R}iemann
              zeta function},
   JOURNAL = {Q. J. Math.},
  FJOURNAL = {The Quarterly Journal of Mathematics},
    VOLUME = {70},
      YEAR = {2019},
    NUMBER = {4},
     PAGES = {1387--1396},
      ISSN = {0033-5606,1464-3847},
   MRCLASS = {11M06},
  MRNUMBER = {4045106},
MRREVIEWER = {Timothy\ S.\ Trudgian},
       DOI = {10.1093/qmathj/haz027},
       URL = {https://doi.org/10.1093/qmathj/haz027},
}

@article {2009Soundararajan,
    AUTHOR = {Soundararajan, Kannan},
     TITLE = {Moments of the {R}iemann zeta function},
   JOURNAL = {Ann. of Math. (2)},
  FJOURNAL = {Annals of Mathematics. Second Series},
    VOLUME = {170},
      YEAR = {2009},
    NUMBER = {2},
     PAGES = {981--993},
      ISSN = {0003-486X,1939-8980},
   MRCLASS = {11M06 (11M50)},
  MRNUMBER = {2552116},
MRREVIEWER = {Steven\ Joel\ Miller},
       DOI = {10.4007/annals.2009.170.981},
       URL = {https://doi.org/10.4007/annals.2009.170.981},
}

@misc{2013Harper,
      title={Sharp conditional bounds for moments of the Riemann zeta function},
      author={Adam J. Harper},
      year={2013},
      eprint={1305.4618},
      archivePrefix={arXiv},
      primaryClass={math.NT},
      url={https://arxiv.org/abs/1305.4618},
}

@article {2023Ge,
    AUTHOR = {Ge, Fan},
     TITLE = {Mean values of the logarithmic derivative of the {R}iemann
              zeta-function near the critical line},
   JOURNAL = {Mathematika},
  FJOURNAL = {Mathematika. A Journal of Pure and Applied Mathematics},
    VOLUME = {69},
      YEAR = {2023},
    NUMBER = {2},
     PAGES = {562--572},
      ISSN = {0025-5793,2041-7942},
   MRCLASS = {11M06 (11M26)},
  MRNUMBER = {4570017},
MRREVIEWER = {Keiju\ Sono},
       DOI = {10.1112/mtk.12194},
       URL = {https://doi.org/10.1112/mtk.12194},
}

@article {1944Selberg,
    AUTHOR = {Selberg, Atle},
     TITLE = {On the remainder in the formula for {$N(T)$}, the number of
              zeros of {$\zeta(s)$} in the strip {$0<t<T$}},
   JOURNAL = {Avh. Norske Vid.-Akad. Oslo I},
  FJOURNAL = {Avhandlinger Utgitt av det Norske Videnskaps-Akademi i Oslo.
              I. Matematisk-Naturvitenskapelig Klasse},
    VOLUME = {1944},
      YEAR = {1944},
    NUMBER = {1},
     PAGES = {27},
      ISSN = {0549-7019},
   MRCLASS = {10.0X},
  MRNUMBER = {15426},
MRREVIEWER = {E.\ C.\ Titchmarsh},
}

@article {1943Selberg,
    AUTHOR = {Selberg, Atle},
     TITLE = {On the normal density of primes in small intervals, and the
              difference between consecutive primes},
   JOURNAL = {Arch. Math. Naturvid.},
  FJOURNAL = {Archiv for Mathematik og Naturvidenskab},
    VOLUME = {47},
      YEAR = {1943},
    NUMBER = {6},
     PAGES = {87--105},
      ISSN = {0365-4524},
   MRCLASS = {10.0X},
  MRNUMBER = {12624},
MRREVIEWER = {E.\ H.\ Linfoot},
}

@article{1927HardyInghamPolya,
    author = {Hardy, Godfrey Harold and Ingham, Albert Edward and Pólya, G.},
    title = {Theorems concerning mean values of analytic functions},
    journal = {Proc. R. Soc. Lond. A},
    volume = {113},
    number = {765},
    pages = {542-569},
    year = {1927},
    month = {01},
    doi = {10.1098/rspa.1927.0007},
    url = {https://doi.org/10.1098/rspa.1927.0007},
    %eprint = {https://royalsocietypublishing.org/rspa/article-pdf/113/765/542/24620/rspa.1927.0007.pdf},
}

@article {1923HardyLittlewood,
    AUTHOR = {Hardy, G. H. and Littlewood, J. E.},
     TITLE = {The {A}pproximate {F}unctional {E}quation in the {T}heory of
              the {Z}eta-{F}unction, with {A}pplications to the
              {D}ivisor-{P}roblems of {D}irichlet and {P}iltz},
   JOURNAL = {Proc. London Math. Soc. (2)},
  FJOURNAL = {Proceedings of the London Mathematical Society. Second Series},
    VOLUME = {21},
      YEAR = {1923},
     PAGES = {39--74},
      ISSN = {0024-6115},
   MRCLASS = {99-04},
  MRNUMBER = {1575368},
       DOI = {10.1112/plms/s2-21.1.39},
       URL = {https://doi.org/10.1112/plms/s2-21.1.39},
}

@misc{2026Alpoge,
  author       = {Alp{\"{o}}ge, Levent},
  %title        = {Remark on the {Riemann Hypothesis} and {Lean} formalization},
  year         = {2026},
  month        = {nov},
  howpublished = {\url{https://alpo.ge/remark.pdf}},
  note         = {Informal announcement note}
}

@misc{2026GouWangXu,
  title={Landau's problems through ratios of $L$-functions},
  author={Haozhe Gou and Victor Wang and Max Wenqiang Xu},
  year={2026},
  eprint={2611.00423v1},
  %howpublished={hexagon:2611.00423v1},
  archivePrefix={hexagon},
  primaryClass={math.NT},
  url={https://hexagonmath.org/2611.00423v1},
  eprinttype={arxiv},
  note={Preprint},
}

@misc{2026Lee,
      title={The Hardy-Littlewood asymptotic for prime pairs of fixed even difference from a uniform zeta-ratios conjecture},
      author={SeungJu Lee},
      year={2026},
      eprint={2610.32672},
      archivePrefix={arXiv},
      primaryClass={math.NT},
      url={https://arxiv.org/abs/2610.32672},
	  note={Preprint},
}

@article {2001GoldstonGonekMontgomery,
    AUTHOR = {Goldston, D. A. and Gonek, S. M. and Montgomery, H. L.},
     TITLE = {Mean values of the logarithmic derivative of the {R}iemann
              zeta-function with applications to primes in short intervals},
   JOURNAL = {J. Reine Angew. Math.},
  FJOURNAL = {Journal f\"ur die Reine und Angewandte Mathematik. [Crelle's
              Journal]},
    VOLUME = {537},
      YEAR = {2001},
     PAGES = {105--126},
      ISSN = {0075-4102,1435-5345},
   MRCLASS = {11M06 (11M26 11N05)},
  MRNUMBER = {1856259},
MRREVIEWER = {David\ W.\ Farmer},
       DOI = {10.1515/crll.2001.060},
       URL = {https://doi.org/10.1515/crll.2001.060},
}

@article {2016ConreyKeating,
    AUTHOR = {Conrey, Brian and Keating, Jonathan P.},
     TITLE = {Pair correlation and twin primes revisited},
   JOURNAL = {Proc. A},
  FJOURNAL = {Proceedings A},
    VOLUME = {472},
      YEAR = {2016},
    NUMBER = {2194},
     PAGES = {20160548, 11},
      ISSN = {1364-5021,1471-2946},
   MRCLASS = {11M50 (11M06)},
  MRNUMBER = {3592343},
MRREVIEWER = {Sandro\ Bettin},
       DOI = {10.1098/rspa.2016.0548},
       URL = {https://doi.org/10.1098/rspa.2016.0548},
}

@misc{2024DuttaGhoshalRajkumar,
      title={Shifted second moment of the Riemann zeta function and a Fourier type kernel},
      author={Parikshit Dutta and Debashis Ghoshal and Krishnan Rajkumar},
      year={2024},
      eprint={2408.04247},
      archivePrefix={arXiv},
      primaryClass={math.NT},
      url={https://arxiv.org/abs/2408.04247},
	  note={Preprint},
}

@book {1996WhittakerWatson,
    AUTHOR = {Whittaker, E. T. and Watson, G. N.},
     TITLE = {A course of modern analysis},
    SERIES = {Cambridge Mathematical Library},
      %NOTE = {An introduction to the general theory of infinite processes
      %        and of analytic functions; with an account of the principal
      %        transcendental functions,
      %        Reprint of the fourth (1927) edition},
 PUBLISHER = {Cambridge University Press, Cambridge},
      YEAR = {1996},
     %PAGES = {vi+608},
     ISBN = {0-521-58807-3},
   MRCLASS = {01A75 (30-01 33-01)},
  MRNUMBER = {1424469},
       DOI = {10.1017/CBO9780511608759},
       URL = {https://doi.org/10.1017/CBO9780511608759},
}

@article {2015LiRadziwill,
    AUTHOR = {Li, Xiannan and Radziwi\l\l, Maksym},
     TITLE = {The {R}iemann zeta function on vertical arithmetic
              progressions},
   JOURNAL = {Int. Math. Res. Not. IMRN},
  FJOURNAL = {International Mathematics Research Notices. IMRN},
      YEAR = {2015},
    NUMBER = {2},
     PAGES = {325--354},
      ISSN = {1073-7928,1687-0247},
   MRCLASS = {11M06},
  MRNUMBER = {3340323},
MRREVIEWER = {Alessandro\ Languasco},
       DOI = {10.1093/imrn/rnt197},
       URL = {https://doi.org/10.1093/imrn/rnt197},
}

@article {2010Bettin,
    AUTHOR = {Bettin, Sandro},
     TITLE = {The second moment of the {R}iemann zeta function with
              unbounded shifts},
   JOURNAL = {Int. J. Number Theory},
  FJOURNAL = {International Journal of Number Theory},
    VOLUME = {6},
      YEAR = {2010},
    NUMBER = {8},
     PAGES = {1933--1944},
      ISSN = {1793-0421,1793-7310},
   MRCLASS = {11M06},
  MRNUMBER = {2755480},
MRREVIEWER = {Steven\ Joel\ Miller},
       DOI = {10.1142/S1793042110003861},
       URL = {https://doi.org/10.1142/S1793042110003861},
}

@article {2017BettinChandeeRadziwill,
    AUTHOR = {Bettin, Sandro and Chandee, Vorrapan and Radziwi\l\l, Maksym},
     TITLE = {The mean square of the product of the {R}iemann zeta-function
              with {D}irichlet polynomials},
   JOURNAL = {J. Reine Angew. Math.},
  FJOURNAL = {Journal f\"ur die Reine und Angewandte Mathematik. [Crelle's
              Journal]},
    VOLUME = {729},
      YEAR = {2017},
     PAGES = {51--79},
      ISSN = {0075-4102,1435-5345},
   MRCLASS = {11M06},
  MRNUMBER = {3680370},
MRREVIEWER = {Timothy\ S.\ Trudgian},
       DOI = {10.1515/crelle-2014-0133},
       URL = {https://doi.org/10.1515/crelle-2014-0133},
}

@article {1985BalasubramanianConreyHeathBrown,
    AUTHOR = {Balasubramanian, R. and Conrey, J. B. and Heath-Brown, D. R.},
     TITLE = {Asymptotic mean square of the product of the {R}iemann
              zeta-function and a {D}irichlet polynomial},
   JOURNAL = {J. Reine Angew. Math.},
  FJOURNAL = {Journal f\"ur die Reine und Angewandte Mathematik. [Crelle's
              Journal]},
    VOLUME = {357},
      YEAR = {1985},
     PAGES = {161--181},
      ISSN = {0075-4102,1435-5345},
   MRCLASS = {11M26 (11M20)},
  MRNUMBER = {783539},
MRREVIEWER = {Matti\ Jutila},
       DOI = {10.1515/crll.1985.357.161},
       URL = {https://doi.org/10.1515/crll.1985.357.161},
}

@misc{2026BuiFloreaHeycock,
      title={Small values of the Riemann zeta-function near the critical line},
      author={Hung M. Bui and Alexandra Florea and André Heycock},
      year={2026},
      eprint={2610.27591},
      archivePrefix={arXiv},
      primaryClass={math.NT},
      url={https://arxiv.org/abs/2610.27591},
	  note={Preprint}
}

@article {2011Chandee,
    AUTHOR = {Chandee, Vorrapan},
     TITLE = {On the correlation of shifted values of the {R}iemann zeta
              function},
   JOURNAL = {Q. J. Math.},
  FJOURNAL = {The Quarterly Journal of Mathematics},
    VOLUME = {62},
      YEAR = {2011},
    NUMBER = {3},
     PAGES = {545--572},
      ISSN = {0033-5606,1464-3847},
   MRCLASS = {11M06},
  MRNUMBER = {2825471},
MRREVIEWER = {Matthew\ P.\ Young},
       DOI = {10.1093/qmath/haq008},
       URL = {https://doi.org/10.1093/qmath/haq008},
}

@article{2024BuiFlorea,
    AUTHOR = {Bui, Hung M. and Florea, Alexandra},
     TITLE = {Negative moments of the {R}iemann zeta-function},
   JOURNAL = {J. Reine Angew. Math.},
  FJOURNAL = {Journal f\"ur die Reine und Angewandte Mathematik. [Crelle's
              Journal]},
    VOLUME = {806},
      YEAR = {2024},
     PAGES = {247--288},
      ISSN = {0075-4102,1435-5345},
   MRCLASS = {11M06},
  MRNUMBER = {4685090},
MRREVIEWER = {Adam\ J.\ Harper},
       DOI = {10.1515/crelle-2023-0091},
       URL = {https://doi.org/10.1515/crelle-2023-0091},
}

@article {2024BettinFazzari,
    AUTHOR = {Bettin, Sandro and Fazzari, Alessandro},
     TITLE = {A weighted one-level density of the non-trivial zeros of the
              {R}iemann zeta-function},
   JOURNAL = {Math. Z.},
  FJOURNAL = {Mathematische Zeitschrift},
    VOLUME = {307},
      YEAR = {2024},
    NUMBER = {2},
     PAGES = {Paper No. 32, 23},
      ISSN = {0025-5874,1432-1823},
   MRCLASS = {11M26},
  MRNUMBER = {4745760},
MRREVIEWER = {Chandler\ Chase\ Corrigan},
       DOI = {10.1007/s00209-024-03496-7},
       URL = {https://doi.org/10.1007/s00209-024-03496-7},
}

@article {2023BuiFloreaKeating,
    AUTHOR = {Bui, Hung M. and Florea, Alexandra and Keating, Jonathan P.},
     TITLE = {The ratios conjecture and upper bounds for negative moments of
              {$L$}-functions over function fields},
   JOURNAL = {Trans. Amer. Math. Soc.},
  FJOURNAL = {Transactions of the American Mathematical Society},
    VOLUME = {376},
      YEAR = {2023},
    NUMBER = {6},
     PAGES = {4453--4510},
      ISSN = {0002-9947,1088-6850},
   MRCLASS = {11R59 (11M06 11M50)},
  MRNUMBER = {4586817},
MRREVIEWER = {Qiao\ Zhang},
       DOI = {10.1090/tran/8907},
       URL = {https://doi.org/10.1090/tran/8907},
}

@article {2010CarneiroChandee,
    AUTHOR = {Carneiro, Emanuel and Chandee, Vorrapan},
     TITLE = {Bounding {$\zeta(s)$} in the critical strip},
   JOURNAL = {J. Number Theory},
  FJOURNAL = {Journal of Number Theory},
    VOLUME = {131},
      YEAR = {2011},
    NUMBER = {3},
     PAGES = {363--384},
      ISSN = {0022-314X,1096-1658},
   MRCLASS = {11M06},
  MRNUMBER = {2739041},
MRREVIEWER = {Steven\ Joel\ Miller},
       DOI = {10.1016/j.jnt.2010.08.002},
       URL = {https://doi.org/10.1016/j.jnt.2010.08.002},
}

@article {2010HughesYoung,
    AUTHOR = {Hughes, C. P. and Young, Matthew P.},
     TITLE = {The twisted fourth moment of the {R}iemann zeta function},
   JOURNAL = {J. Reine Angew. Math.},
  FJOURNAL = {Journal f\"ur die Reine und Angewandte Mathematik. [Crelle's
              Journal]},
    VOLUME = {641},
      YEAR = {2010},
     PAGES = {203--236},
      ISSN = {0075-4102,1435-5345},
   MRCLASS = {11M06},
  MRNUMBER = {2643931},
MRREVIEWER = {Arnaud\ Chadozeau},
       DOI = {10.1515/CRELLE.2010.034},
       URL = {https://doi.org/10.1515/CRELLE.2010.034},
}

@article {2008ConreyFarmerZirnbauer,
    AUTHOR = {Conrey, Brian and Farmer, David W. and Zirnbauer, Martin R.},
     TITLE = {Autocorrelation of ratios of {$L$}-functions},
   JOURNAL = {Commun. Number Theory Phys.},
  FJOURNAL = {Communications in Number Theory and Physics},
    VOLUME = {2},
      YEAR = {2008},
    NUMBER = {3},
     PAGES = {593--636},
      ISSN = {1931-4523,1931-4531},
   MRCLASS = {11M26},
  MRNUMBER = {2482944},
MRREVIEWER = {Steven\ Joel\ Miller},
       DOI = {10.4310/CNTP.2008.v2.n3.a4},
       URL = {https://doi.org/10.4310/CNTP.2008.v2.n3.a4},
}

@article {2007ConreySnaith,
    AUTHOR = {Conrey, J. B. and Snaith, N. C.},
     TITLE = {Applications of the {$L$}-functions ratios conjectures},
   JOURNAL = {Proc. Lond. Math. Soc. (3)},
  FJOURNAL = {Proceedings of the London Mathematical Society. Third Series},
    VOLUME = {94},
      YEAR = {2007},
    NUMBER = {3},
     PAGES = {594--646},
      ISSN = {0024-6115,1460-244X},
   MRCLASS = {11M26 (11M06 15A52)},
  MRNUMBER = {2325314},
MRREVIEWER = {S.\ W.\ Graham},
       DOI = {10.1112/plms/pdl021},
       URL = {https://doi.org/10.1112/plms/pdl021},
}

@article {2000KeatingSnaith,
    AUTHOR = {Keating, J. P. and Snaith, N. C.},
     TITLE = {Random matrix theory and {$\zeta(1/2+it)$}},
   JOURNAL = {Comm. Math. Phys.},
  FJOURNAL = {Communications in Mathematical Physics},
    VOLUME = {214},
      YEAR = {2000},
    NUMBER = {1},
     PAGES = {57--89},
      ISSN = {0010-3616,1432-0916},
   MRCLASS = {11M26 (15A52 82B41)},
  MRNUMBER = {1794265},
MRREVIEWER = {Ze\'ev\ Rudnick},
       DOI = {10.1007/s002200000261},
       URL = {https://doi.org/10.1007/s002200000261},
}

@article {2005CFKRS,
    AUTHOR = {Conrey, J. B. and Farmer, D. W. and Keating, J. P. and
              Rubinstein, M. O. and Snaith, N. C.},
     TITLE = {Integral moments of {$L$}-functions},
   JOURNAL = {Proc. London Math. Soc. (3)},
  FJOURNAL = {Proceedings of the London Mathematical Society. Third Series},
    VOLUME = {91},
      YEAR = {2005},
    NUMBER = {1},
     PAGES = {33--104},
      ISSN = {0024-6115,1460-244X},
   MRCLASS = {11M26},
  MRNUMBER = {2149530},
MRREVIEWER = {K.\ Soundararajan},
       DOI = {10.1112/S0024611504015175},
       URL = {https://doi.org/10.1112/S0024611504015175},
}

@book {IKANT,
    AUTHOR = {Iwaniec, Henryk and Kowalski, Emmanuel},
     TITLE = {Analytic number theory},
    SERIES = {American Mathematical Society Colloquium Publications},
    VOLUME = {53},
 PUBLISHER = {American Mathematical Society, Providence, RI},
      YEAR = {2004},
     %PAGES = {xii+615},
      ISBN = {0-8218-3633-1},
   MRCLASS = {11-02 (11Fxx 11Lxx 11Mxx 11Nxx)},
  MRNUMBER = {2061214},
MRREVIEWER = {K.\ Soundararajan},
       DOI = {10.1090/coll/053},
       URL = {https://doi.org/10.1090/coll/053},
}

@article {1993Farmer,
    AUTHOR = {Farmer, David W.},
     TITLE = {Long mollifiers of the {R}iemann zeta-function},
   JOURNAL = {Mathematika},
  FJOURNAL = {Mathematika. A Journal of Pure and Applied Mathematics},
    VOLUME = {40},
      YEAR = {1993},
    NUMBER = {1},
     PAGES = {71--87},
      ISSN = {0025-5793},
   MRCLASS = {11M26},
  MRNUMBER = {1239132},
MRREVIEWER = {Daniel\ A.\ Goldston},
       DOI = {10.1112/S0025579300013723},
       URL = {https://doi.org/10.1112/S0025579300013723},
}

@article {1989GonekNegativeMoments,
    AUTHOR = {Gonek, S. M.},
     TITLE = {On negative moments of the {R}iemann zeta-function},
   JOURNAL = {Mathematika},
  FJOURNAL = {Mathematika. A Journal of Pure and Applied Mathematics},
    VOLUME = {36},
      YEAR = {1989},
    NUMBER = {1},
     PAGES = {71--88},
      ISSN = {0025-5793},
   MRCLASS = {11M06},
  MRNUMBER = {1014202},
MRREVIEWER = {Matti\ Jutila},
       DOI = {10.1112/S0025579300013589},
       URL = {https://doi.org/10.1112/S0025579300013589},
}

@article {1973MontgomeryVaughan,
    AUTHOR = {Montgomery, H. L. and Vaughan, R. C.},
     TITLE = {Hilbert's inequality},
   JOURNAL = {J. London Math. Soc. (2)},
  FJOURNAL = {Journal of the London Mathematical Society. Second Series},
    VOLUME = {8},
      YEAR = {1974},
     PAGES = {73--82},
      ISSN = {0024-6107,1469-7750},
   MRCLASS = {10C15 (10E25 10H05)},
  MRNUMBER = {337775},
MRREVIEWER = {E.\ Grosswald},
       DOI = {10.1112/jlms/s2-8.1.73},
       URL = {https://doi.org/10.1112/jlms/s2-8.1.73},
}

@article {1928Ingham,
    AUTHOR = {Ingham, A. E.},
     TITLE = {Mean-value theorems in the theory of the {R}iemann
              zeta-function},
   JOURNAL = {Proc. London Math. Soc. (2)},
  FJOURNAL = {Proceedings of the London Mathematical Society. Second Series},
    VOLUME = {27},
      YEAR = {1927},
    NUMBER = {4},
     PAGES = {273--300},
      ISSN = {0024-6115},
   MRCLASS = {99-04},
  MRNUMBER = {1575391},
       DOI = {10.1112/plms/s2-27.1.273},
       URL = {https://doi.org/10.1112/plms/s2-27.1.273},
}

@article {1918HardyLittlewood,
    AUTHOR = {Hardy, G. H. and Littlewood, J. E.},
     TITLE = {Contributions to the theory of the {R}iemann zeta-function and
              the theory of the distribution of primes},
   JOURNAL = {Acta Math.},
  FJOURNAL = {Acta Mathematica},
    VOLUME = {41},
      YEAR = {1916},
    NUMBER = {1},
     PAGES = {119--196},
      ISSN = {0001-5962,1871-2509},
   MRCLASS = {99-04},
  MRNUMBER = {1555148},
       DOI = {10.1007/BF02422942},
       URL = {https://doi.org/10.1007/BF02422942},
}

@misc{2024Wang,
      title={Notes on zeta ratio stabilization}, 
      author={Victor Y. Wang},
      year={2024},
      eprint={2402.01214},
      archivePrefix={arXiv},
      primaryClass={math.NT},
      url={https://arxiv.org/abs/2402.01214}, 
	  note={Preprint},
}

@article {1951ErdelyiTricomi,
    AUTHOR = {Tricomi, F. G. and Erd\'elyi, A.},
     TITLE = {The asymptotic expansion of a ratio of gamma functions},
   JOURNAL = {Pacific J. Math.},
  FJOURNAL = {Pacific Journal of Mathematics},
    VOLUME = {1},
      YEAR = {1951},
     PAGES = {133--142},
      ISSN = {0030-8730,1945-5844},
   MRCLASS = {33.0X},
  MRNUMBER = {43948},
MRREVIEWER = {H.\ A.\ Lauwerier},
       URL = {http://projecteuclid.org/euclid.pjm/1102613160},
}
